\documentclass[12pt,a4paper]{article}

\usepackage{amsmath,amsthm,amssymb,color}
\usepackage[noadjust,sort]{cite}
\usepackage{booktabs,array}
\usepackage{hyperref}
\hypersetup{pdftitle={Upper bounds for Ramsey numbers for regular induced subgraphs of order six},pdfauthor={Paul W. Dyson}}

\usepackage[font=small,labelfont=bf]{caption}
\normalsize

\newtheorem{thm}{Theorem}[section]
\newtheorem{cor}[thm]{Corollary}
\newtheorem{lemma}[thm]{Lemma}
\theoremstyle{definition}
\newtheorem{defn}[thm]{Definition}
\theoremstyle{remark}
\newtheorem{remark}[thm]{Remark}
\numberwithin{equation}{section}

\newcommand{\st}{\mathrel{:}}
\newcommand{\abs}[1]{\lvert#1\rvert}
\newcommand{\Neq}[1]{N_{#1}}
\newcommand{\Nge}[1]{N_{\ge#1}}
\newcommand{\Req}[1]{\mathcal{R}_{#1}}
\newcommand{\Rge}[1]{\mathcal{R}_{\ge#1}}
\newcommand{\R}{\mathcal{R}}
\newcommand{\Nb}{\overline{N}}
\newcommand{\Kbar}[1]{\overline{K}_{#1}}
\newcommand{\win}[3]{W(#1;#2,#3)}

\newcommand{\gfsEight}{5{,}170}%
\newcommand{\gfsNine}{62{,}886}%
\newcommand{\gfsTen}{964{,}697}%
\newcommand{\gfsEleven}{14{,}694{,}717}%
\newcommand{\gfsTwelve}{161{,}279{,}434}%
\newcommand{\gfsThirteen}{817{,}598{,}784}%
\newcommand{\gfsFourteen}{1{,}038{,}018{,}253}%
\newcommand{\gfsFifteen}{147{,}039{,}638}%
\newcommand{\gfsSixteen}{746{,}927}%
\newcommand{\gffEight}{8{,}784}%
\newcommand{\gffNine}{142{,}939}%
\newcommand{\gffTen}{3{,}233{,}572}%
\newcommand{\gffEleven}{78{,}508{,}480}%
\newcommand{\gffTwelve}{1{,}428{,}573{,}544}%
\newcommand{\gffThirteen}{12{,}128{,}495{,}709}%
\newcommand{\gffFourteen}{26{,}340{,}202{,}280}%
\newcommand{\gffFifteen}{7{,}139{,}687{,}040}%
\newcommand{\gffSixteen}{116{,}569{,}872}%
\newcommand{\gffSeventeen}{62{,}560}%
\newcommand{\efsEight}{5{,}229}%
\newcommand{\efsNine}{64{,}532}%
\newcommand{\efsTen}{1{,}028{,}160}%
\newcommand{\efsEleven}{17{,}042{,}043}%
\newcommand{\efsTwelve}{221{,}113{,}293}%
\newcommand{\efsThirteen}{1{,}544{,}187{,}827}%
\newcommand{\efsFourteen}{3{,}595{,}508{,}658}%
\newcommand{\efsFifteen}{1{,}620{,}619{,}632}%
\newcommand{\efsSixteen}{87{,}371{,}120}%
\newcommand{\efsSeventeen}{721{,}655}%
\newcommand{\efsEighteen}{1{,}728}%
\newcommand{\effEight}{8{,}866}%
\newcommand{\effNine}{145{,}901}%
\newcommand{\effTen}{3{,}402{,}468}%
\newcommand{\effEleven}{88{,}912{,}774}%
\newcommand{\effTwelve}{1{,}897{,}345{,}075}%
\newcommand{\effThirteen}{22{,}043{,}129{,}327}%
\newcommand{\effFourteen}{84{,}859{,}959{,}378}%
\newcommand{\effFifteen}{62{,}389{,}165{,}652}%
\newcommand{\effSixteen}{5{,}680{,}768{,}191}%
\newcommand{\effSeventeen}{103{,}355{,}476}%
\newcommand{\effEighteen}{2{,}095{,}902}%
\newcommand{\effNineteen}{66{,}088}%
\newcommand{\effTwenty}{3{,}004}%
\newcommand{\gfsxEight}{9{,}587}%
\newcommand{\gfsxNine}{165{,}591}%
\newcommand{\gfsxTen}{4{,}245{,}197}%
\newcommand{\gfsxEleven}{134{,}671{,}494}%
\newcommand{\nDMnine}{191{,}776}%
\newcommand{\nDMtwenty}{49{,}871{,}540}%
\newcommand{\nDMtenFourFive}{532{,}229}%
\newcommand{\nGsix}{151{,}306{,}305}%
\newcommand{\nGfourA}{2{,}482{,}158}%
\newcommand{\nGthreeFourteen}{15{,}917{,}184}%
\newcommand{\nGthreeFifteen}{1{,}755{,}248}%
\newcommand{\nGthreeSixteen}{49{,}280}%
\newcommand{\nGthreeMinOne}{73{,}541}%
\newcommand{\nGDthree}{49{,}262{,}597}%
\newcommand{\nGDtwo}{62{,}771{,}378}%
\newcommand{\nGDone}{18{,}761{,}313}%
\newcommand{\nGfourGtwo}{198{,}688}%
\newcommand{\nGfourGthree}{167{,}661}%
\newcommand{\nGfourGfour}{14{,}312}%
\newcommand{\nDtenSample}{10{,}000}%
\newcommand{\nDtwelveSeeds}{20{,}000}%
\newcommand{\nDelevenItems}{1{,}921}%
\newcommand{\nDelNineteen}{6{,}156}%
\newcommand{\nDelNineteenDistinct}{4{,}938}%
\newcommand{\nDfivePairs}{622{,}066{,}610}%
\newcommand{\nKfiveThirteen}{14{,}952{,}027}%
\newcommand{\nKsixThirteen}{6{,}634}%
\newcommand{\nHsevenB}{2{,}336}%
\newcommand{\nHeightB}{1{,}165{,}190}%
\newcommand{\nHnineB}{13{,}988{,}649}%
\newcommand{\nHtenA}{5{,}362{,}632}%
\newcommand{\nHelevenB}{14{,}716{,}541}%
\newcommand{\nHtwelveA}{814{,}667}%
\newcommand{\nHthirteenB}{2{,}497{,}250}%
\newcommand{\nHfourteenB}{754{,}071}%
\newcommand{\nHfifteenA}{17{,}722}%
\newcommand{\nHfifteenB}{93{,}857}%
\newcommand{\nPoolGeASixteen}{36{,}028}%
\newcommand{\nPoolGeBSixteen}{1{,}863{,}405}%
\newcommand{\nPoolEqBSeventeen}{13{,}610{,}079}%
\newcommand{\nPoolEqBEighteen}{259{,}905}%
\newcommand{\nPoolEqBNineteen}{7{,}963}%
\newcommand{\nEtenbOpen}{2{,}692}%
\newcommand{\nEteneKept}{51{,}765}%
\newcommand{\nEteneB}{6{,}537}%
\newcommand{\nQallCpuH}{11{,}839}%
\newcommand{\nPConeSides}{215{,}609}%
\newcommand{\nSthirteenHybrid}{48{,}869{,}512}%
\newcommand{\nSelevenHybrid}{18{,}761{,}313}%
\newcommand{\nHybridStep}{1{,}000}%
\newcommand{\nRFeTen}{1{,}003}%
\newcommand{\nRFoTwentyFive}{1{,}002}%
\newcommand{\nRFcontrols}{1{,}510}%
\newcommand{\nTtwentyNineRecord}{174{,}423{,}753}%
\newcommand{\nKelevenB}{141{,}246}%
\newcommand{\nPCtwoGraphs}{100{,}000}%
\newcommand{\nPCtwoSides}{2{,}420{,}551}%
\newcommand{\tsixAfourteen}{14{,}964{,}313}%
\newcommand{\tsixAfifteen}{950{,}352}%
\newcommand{\tsixPfourteen}{59{,}857{,}252}%
\newcommand{\tsixPfifteen}{1{,}900{,}704}%
\newcommand{\tsixPsixteen}{36{,}028}%
\newcommand{\tsixWfourteen}{15{,}846{,}642}%
\newcommand{\tsixWfifteen}{1{,}752{,}287}%
\newcommand{\tsixWsixteen}{49{,}242}%
\newcommand{\tsixAthirteen}{20{,}114{,}996}%
\newcommand{\tsixPthirteen}{221{,}264{,}956}%
\newcommand{\tsixAtwelve}{10{,}349{,}714}%
\newcommand{\tsixPtwelve}{331{,}190{,}848}%
\newcommand{\tsixAeleven}{5{,}604{,}028}%
\newcommand{\tsixPeleven}{773{,}355{,}864}%
\newcommand{\tsixBdtwo}{337{,}026}%
\newcommand{\tsixBdthree}{1{,}247{,}582}%
\newcommand{\tsixBdfour}{1{,}329{,}977}%
\newcommand{\tsixBdfive}{329{,}604}%
\newcommand{\tsixPdtwo}{674{,}052}%
\newcommand{\tsixPdthree}{4{,}990{,}328}%
\newcommand{\tsixPdfour}{13{,}299{,}770}%
\newcommand{\tsixPdfive}{9{,}558{,}516}%
\newcommand{\tsixBdsix}{914{,}794}%
\newcommand{\tsixBdseven}{197{,}538}%
\newcommand{\tsixBdeight}{41{,}953}%
\newcommand{\tsixPdsix}{103{,}371{,}722}%
\newcommand{\tsixPdseven}{122{,}473{,}560}%
\newcommand{\tsixPdeight}{216{,}897{,}010}%
\newcommand{\tsixAdnine}{6{,}093}%
\newcommand{\tsixBdnine}{4{,}771}%
\newcommand{\tsixPdnine}{29{,}069{,}703}%
\newcommand{\tsixBDeight}{28{,}474}%
\newcommand{\tsixPDeight}{147{,}210{,}580}%
\newcommand{\nQallOpen}{27{,}107}%
\newcommand{\gthsEleven}{1{,}562}%
\newcommand{\nSnineteen}{127{,}740}%
\newcommand{\nSnineteenPool}{127{,}553}%
\newcommand{\nSnineteenNew}{187}%

\begin{document}

\title{Upper bounds for Ramsey numbers for regular induced subgraphs of order six}
\author{
Paul W. Dyson \\
\small Independent researcher \\[-0.5ex]
\small Sydney, Australia \\[-0.5ex]
\small\tt pwdyson@yahoo.com
}

\date{December 2026}

\maketitle

\begin{abstract}
Let $\Nge 6$ be the least $n$ such that every graph on $n$ vertices has a regular induced subgraph on at least six
vertices, and $\Neq 6$ the least $n$ such that every graph on $n$ vertices has a regular induced subgraph on exactly six
vertices. The best previous bounds were $21\le\Nge 6\le 35$ and $28\le\Neq 6\le 160$, the last being the Ramsey bound. We
prove $\Nge 6\le 29$ and $\Neq 6\le 52$. On the way we determine two off-diagonal values: the least $n$ such that every
graph on $n$ vertices with no regular induced subgraph on six or more vertices contains $K_5$ is $20$, and the corresponding value for regular induced subgraphs on exactly six vertices is $27$. We also show
that, up to isomorphism, there are exactly $324$ graphs on $19$ vertices and exactly $\nGsix$ graphs on $18$ vertices with no regular induced
subgraph on six or more vertices and no $K_5$. The proofs start from the classical Ramsey
recurrence and exhaustive generation of the small cases. Two tools bound the possible neighbourhoods of a vertex: a
degree bound from the compatible adjacency patterns into its non-neighbourhood, and a necessary condition on those
patterns (the window test) that also applies, with a lower minimum degree, to induced subgraphs, and so can prune the
generation.
The remaining cases are settled by computer searches that glue a neighbourhood to a non-neighbourhood.
\end{abstract}

\noindent Keywords: regular induced subgraph, Ramsey number, Erd\H{o}s problem, computer search

\noindent AMS Subject classifications: 05C55; 05C35, 05D10

\section{Introduction}\label{s:intro}

All graphs are finite, undirected and simple. Following~\cite{DM25}, for positive integers $k,n$ let $\Req k(n)$ be the
set of graphs on $n$ vertices with no regular induced subgraph of order~$k$, and $\Rge k(n)$ the set of graphs on $n$
vertices with no regular induced subgraph of order at least~$k$. Both properties are inherited by induced subgraphs (the classes are \emph{hereditary}), and
both sets are empty for large $n$ by Ramsey's theorem, so we may define
\begin{align*}
 \Neq k &= \min \bigl\{ n\ge 1 \st \Req k(n)=\emptyset\bigr\}, &
 \Nge k &= \min \bigl\{ n\ge 1 \st \Rge k(n)=\emptyset\bigr\}.
\end{align*}
The problem of estimating $\Nge k$ was raised by Erd\H{o}s, Fajtlowicz and Staton~\cite{E92,E93,E95}; see
also~\cite{FMRS}. Clearly $\Nge k\le\Neq k\le R(k,k)$, where $R(k,k)$ is the diagonal Ramsey number. Bollob\'as (see~\cite{DM25}) and
Alon, Krivelevich and Sudakov~\cite{AKS} gave lower bounds of order $k^2$ up to logarithmic factors, improved
in~\cite{DM25} to $\Nge k\ge((2e)^{-1}-o(1))k^2$. For small $k$, Fajtlowicz, McColgan, Reid and Staton~\cite{FMRS} found
the values for $k\le4$, and the earlier paper~\cite{DM25} determined $\Neq 5=21$ and $\Nge 5=17$ by exhaustive enumeration
and gave the lower bounds
\[
 \Neq 6\ge 28, \qquad \Nge 6\ge 21,
\]
from explicit graphs: $16$ graphs in $\Req 6(27)$ and $\nDMtwenty$ graphs in $\Rge 6(20)$. A complete enumeration of
$\Rge 6$ is out of reach. Freitas Ramos, Barros Hulak and de Queiroz~\cite{FBQ} have recently proved $\Nge6\le35$ by a
different method, with no generation of large graphs: sums of squares over induced subgraphs of order $8$, in the style
of flag algebras, combined with bounds on the common non-neighbourhoods of small cliques. Their work and ours were done
independently; their paper appeared while ours was being completed. For $\Neq6$ no upper bound
better than the Ramsey bound $R(6,6)\le 160$~\cite{Rad} was known. Our main result is the following.

\begin{thm}\label{t:main}
$\Nge 6\le 29$ and $\Neq 6\le 52$.
\end{thm}

Since $K_6$ and its complement $\Kbar 6$ are themselves regular of order~$6$, $\Nge 6$
and $\Neq 6$ are the diagonal values of the off-diagonal parameters
\[
 \Nge 6(s,t)=\min\bigl\{n\st\text{every graph in $\Rge 6(n)$ contains $K_s$ or $\Kbar t$}\bigr\},
\]
and $\Neq 6(s,t)$, defined in the same way from $\Req 6(n)$. The classical recurrence
$R(s,t)\le R(s-1,t)+R(s,t-1)$~\cite{ES35,GG55} holds for them, as for the Ramsey number of any hereditary class
(Theorem~\ref{t:rec}); such numbers were studied by Belmonte, Heggernes, van~'t~Hof, Rafiey and Saei~\cite{BHHRS} for
classes such as perfect graphs, line graphs and circular-arc graphs, and for planar graphs earlier by Steinberg and
Tovey~\cite{ST}. By symmetry the recurrence reduces both problems to the values at $(5,6)$, which rest on the values at
$(4,6)$ and $(5,5)$. We compute the latter exactly (Section~\ref{s:small}) and then the $(5,6)$ values; the complete
lists of Theorem~\ref{t:324} are what the bound on $\Nge6$ rests on.

\begin{thm}\label{t:n56}
$\Nge 6(5,6)=20$ and $\Neq 6(5,6)=27$.
\end{thm}

\begin{thm}\label{t:324}
Up to isomorphism, exactly $324$ graphs in $\Rge 6(19)$ and exactly $\nGsix$ graphs in $\Rge6(18)$ contain
no $K_5$.
\end{thm}

The recurrence alone gives $\Nge6\le2\Nge6(5,6)=40$. At order $39$ Theorem~\ref{t:n56} forces every vertex to have
degree $19$, so the graph is itself regular, and $\Nge6\le39$ (Theorem~\ref{t:rec1}). To go further, the lists of
Theorem~\ref{t:324} confine every degree of a graph in $\Rge6(n)$, $n\ge21$, to $[\,n-18,\,17\,]$
(Section~\ref{s:range}). At $n=29$ a parity argument then leaves, after complementing if necessary, a vertex of degree
$14$ or $16$, whose non-neighbourhoods we generate exhaustively and refute (Section~\ref{s:29}).

For $\Neq6$ the recurrence gives $\Neq6\le2\Neq6(5,6)=54$. In a graph in $\Req6(52)$ every degree is $25$ or $26$ by
Theorem~\ref{t:n56}, and the edge-counting identity of McKay and Radziszowski~\cite{MR97} shows that some vertex has a
neighbourhood with few edges, or a non-neighbourhood whose complement has few edges. We classify such graphs of orders
$25$ and $26$ far enough to exclude them (Section~\ref{s:52}). This strategy, classifying the graphs with extreme edge
counts and letting the identity exclude the rest, goes back to McKay and
Radziszowski's proof of $R(5,5)\le49$~\cite{MR97} and was used by
Angeltveit and McKay to prove $R(5,5)\le46$~\cite{AM24}.

The tools are as follows. If $G$ is a graph with no $K_s$ and no $\Kbar t$ and $u$ is a vertex, then the neighbourhood
$A$ of $u$ has no $K_{s-1}$ and the non-neighbourhood $B$ has no $\Kbar{t-1}$, and $G$ is obtained by \emph{gluing} $A$
to $B$ through $u$ and a set of crossing edges. This decomposition, together with exhaustive lists (\emph{catalogues})
of the two \emph{sides} $A$ and $B$, underlies many computations of
Ramsey numbers; see~\cite{AM18,AM24,Rad}. For triangle-free graphs it
goes back to Grinstead and Roberts~\cite{GR82}; McKay and Radziszowski
used it, with their own gluing algorithm, to prove
$R(4,5)=25$~\cite{MR95}. We write $G=\Gamma(A,B,r)$,
where the \emph{row} $r(a)$ of a vertex $a$ of $A$ is its set of
neighbours in $B$ (Section~\ref{s:glue}).

We add three ingredients. First, for a fixed $B$, two vertices of $A$ can have rows $m$ and $m'$
only if the rows are \emph{compatible}: for some choice of the edge
between the two vertices, adding them to $u$ and $B$ gives a graph in
the class (Section~\ref{s:glue}). In the \emph{compatibility graph},
whose vertices are the rows of $B$, adjacent when compatible and
weighted by how often each can be repeated, a maximum-weight clique
bounds the degree of $u$ in terms of $B$ alone (Lemma~\ref{l:kappa}). Second, a \emph{window test} (Section~\ref{s:window}) asks
whether a multiset of rows exists that satisfies a list of necessary conditions, including bounds on all degrees; it
refutes the great majority of candidate sides before any gluing is attempted, and a refutation passes to every graph
containing the refuted one, with the minimum degree lowered by the number of added vertices. Third, where the catalogues of one side are too large to store, we generate the possible
sides directly, by canonical augmentation~\cite{McK98} with the window test applied at every order
(Section~\ref{s:window}).

Earlier gluing computations already use the pairwise conditions on
rows, with precomputed tables of compatible pairs and a search for sets
of pairwise compatible rows~\cite{GR82,MR95,GoeR1}, bounds on row sizes
and column degrees from degree bounds~\cite{GR82,McZ,MR97,GoeR1,AM24}, and the principle that a failure
for a subgraph passes to every graph containing it~\cite{MR95}. What is new here, to our knowledge, is the
maximum weight of a set of pairwise compatible rows, with weights for
repeated rows, as a bound on $\abs A$ from $B$ alone; the window test, which refutes an individual side from its own rows,
independently of edge counts and without any gluing (earlier work skips
sides by counting edges or degrees over the whole graph~\cite{GR82,MR97,GoeR1,AM24}); and its use, through refutations inherited by larger graphs, to prune
the generation of sides (earlier censuses prune generation by edge
counts~\cite{GoeR1,AM24}).

The paper is organised as follows. Section~\ref{s:basic} gives the definitions and basic lemmas,
Section~\ref{s:small} the small values, Section~\ref{s:glue} the decomposition and the compatibility bound, and
Section~\ref{s:window} the window test. Section~\ref{s:19} proves $\Nge6(5,6)=20$ and the order-$19$ part of
Theorem~\ref{t:324}, Section~\ref{s:18} the order-$18$ part, Section~\ref{s:range} the degree range, and
Section~\ref{s:29} $\Nge 6\le29$. Section~\ref{s:eq27} proves $\Neq6(5,6)=27$ and Section~\ref{s:52} $\Neq6\le52$. These proofs rest on exhaustive computer searches:
Section~\ref{s:verify} describes how the programs were validated and which computations have been checked independently,
and Section~\ref{s:end} gives concluding remarks.

\section{Definitions and basic lemmas}\label{s:basic}

For a graph $G$ and a vertex $v$, $N(v)$ is the neighbourhood of $v$ and $\Nb(v)=V(G)\setminus(N(v)\cup\{v\})$ its
non-neighbourhood. For $S\subseteq V(G)$, $G[S]$ is the induced subgraph and $G-S=G[V(G)\setminus S]$. $\overline G$ is
the complement of $G$, $\Kbar t$ the edgeless graph on $t$ vertices and $e(G)$ the number of edges. For disjoint
$X,Y\subseteq V(G)$, $e(X,Y)$ is the number of edges with one end in $X$ and the other in $Y$. For a statement $P$,
$[P]$ is $1$ if $P$ holds and $0$ otherwise.

Throughout, $\R$ denotes one of the two families $\Rge 6$ and $\Req 6$, and $N(s,t)$ the corresponding $\Nge 6(s,t)$ or
$\Neq 6(s,t)$. We write $\R(n;s,t)$ for the set of graphs in $\R(n)$ with no $K_s$ and no $\Kbar t$, and call its members
\emph{$(s,t)$-graphs} of order~$n$. Thus $N(s,t)$ is the least $n$ with $\R(n;s,t)=\emptyset$, and $N(s,t)-1$ is the
largest order of an $(s,t)$-graph. Since $K_6$ and $\Kbar 6$ are regular, $\R(n;s,t)=\R(n)$ whenever $s,t\ge6$, so
$\Nge 6=\Nge 6(6,6)$ and $\Neq 6=\Neq 6(6,6)$. Table~\ref{tab:notation} collects the notation used in the rest of the
paper. Note that $K(b)$ and $K'(a)$ are maxima over whole catalogues, while $\kappa(B)$, $\kappa'(A)$ and $\kappa_3$ belong
to a single graph.

\begin{table}[htbp]\centering\small
\begin{tabular}{>{\raggedright\arraybackslash}p{2.9cm}>{\raggedright\arraybackslash}p{9.6cm}l}
\toprule
notation & meaning & defined in\\
\midrule
$\Rge6(n)$, $\Req6(n)$ & graphs of order $n$ with no regular induced subgraph of order at least $6$, resp.\ exactly $6$ &
Section~\ref{s:intro}\\
$\R$, $N(s,t)$ & one of the two families; the least $n$ with no $(s,t)$-graph of order $n$ in it & Section~\ref{s:basic}\\
$(s,t)$-graph & a graph in $\R$ with no $K_s$ and no $\Kbar t$ & Section~\ref{s:basic}\\
target & the pair $(s,t)$ under study & Section~\ref{s:glue}\\
witness & an $(s,t)$-graph for the family and target in use & Section~\ref{s:glue}\\
$\Gamma(A,B,r)$, row & the graph glued from $A$ (neighbourhood of $u$) and $B$ (non-neighbourhood) by the rows $r(a)$,
the neighbours of $a\in V(A)$ in $B$ & Section~\ref{s:glue}\\
split, pool & a choice of $u$ and of $(\abs A,\abs B)$; the candidate graphs $A$, $B$ left for it by the tests &
Section~\ref{s:glue}\\
admissible row & a set $m\subseteq V(B)$ such that $B$, $u$ and one vertex adjacent to $u$ with row $m$ form a witness &
Section~\ref{s:glue}\\
compatible, $\mu(m)$ & two rows that can coexist; the number of times a row can be repeated & Section~\ref{s:glue}\\
$\kappa(B)$, $\kappa'(A)$ & largest sum of $\mu(m)$ over a set of pairwise compatible rows of $B$ (of $\overline A$ for the
complemented target): bounds the other side of a single graph & Section~\ref{s:glue}\\
$\kappa_3(B)$, $\kappa_3'(A)$ & the same with every three rows realisable together by three vertices adjacent to $u$ & Section~\ref{s:glue}\\
$K(b)$, $K'(a)$ & the maximum of $\kappa$ over all $B$ of order $b$, of $\kappa'$ over all $A$ of order $a$ &
Section~\ref{s:glue}\\
$\win{d}{\ell}{h}$ & the window test: $d$ rows of $B$, one for each vertex of $A$; every degree in $[\ell,h]$; conditions (W1)--(W6) &
Section~\ref{s:window}\\
$\mathcal P_L(d,X)$ & $X$ has an \emph{$L$-extension of degree $d$}: a $(6,6)$-graph in which a vertex of degree $d$ has non-neighbourhood exactly $X$ (of
order $m$) and every degree lies in $[m+d+1-L,L-1]$ ($L-1$ bounds the degrees and non-degrees of the larger graph) &
Section~\ref{s:29}\\
cut, end check, record & a graph not extended further; the test at the final order; the list of refutations and cuts &
Section~\ref{s:29}\\
\bottomrule
\end{tabular}
\caption{Notation.}
\label{tab:notation}
\end{table}

\begin{lemma}\label{l:hered}
Let $G\in\R(n;s,t)$.
\begin{enumerate}
\item[(a)] Every induced subgraph of $G$ on $m$ vertices is in $\R(m;s,t)$.
\item[(b)] $\overline G\in\R(n;t,s)$. Hence $N(s,t)=N(t,s)$.
\item[(c)] If $\R(n;s,t)=\emptyset$ then $\R(m;s,t)=\emptyset$ for all $m\ge n$.
\end{enumerate}
\end{lemma}

\begin{proof}
A regular induced subgraph of $G[S]$ is a regular induced subgraph of $G$, which gives (a), and (c) follows by deleting
vertices. The complement of a $d$-regular graph of order $k$ is $(k-1-d)$-regular of order $k$, and complementation
exchanges $K_s$ and $\Kbar s$; this gives (b).
\end{proof}

The next theorem is the classical recurrence, due to Greenwood and Gleason~\cite[Theorem~2]{GG55} and implicit
earlier in Erd\H{o}s and Szekeres~\cite[(1), $i=2$, p.~466]{ES35}; it holds in any hereditary class.

\begin{thm}\label{t:rec}
Let $s,t\ge2$. If $G$ is an $(s,t)$-graph and $u\in V(G)$, then $G[N(u)]$ is an $(s-1,t)$-graph and $G[\Nb(u)]$ is an
$(s,t-1)$-graph; hence $\deg u\le N(s-1,t)-1$, $\abs{\Nb(u)}\le N(s,t-1)-1$ and $N(s,t)\le N(s-1,t)+N(s,t-1)$.
\end{thm}

\begin{proof}
Both induced subgraphs are in $\R$ by Lemma~\ref{l:hered}(a). A $K_{s-1}$ in $N(u)$ together with $u$ is a $K_s$, and a
$\Kbar{t-1}$ in $\Nb(u)$ together with $u$ is a $\Kbar t$. Hence $\abs{V(G)}=1+\deg u+\abs{\Nb(u)}\le N(s-1,t)+N(s,t-1)-1$.
\end{proof}

\begin{lemma}[Degree window]\label{l:window}
Let $s,t\ge2$. Every vertex of an $(s,t)$-graph of order $n$ has degree in $[\,n-N(s,t-1),\;N(s-1,t)-1\,]$.
\end{lemma}

\begin{proof}
By Theorem~\ref{t:rec}, $\deg u\le N(s-1,t)-1$ and $\deg u=n-1-\abs{\Nb(u)}\ge n-N(s,t-1)$.
\end{proof}

For $\Rge 6$ the recurrence can be improved by one.

\begin{thm}\label{t:rec1}
Let $s,t\ge2$ with $\Nge6(s-1,t)+\Nge6(s,t-1)\ge7$. Then $\Nge6(s,t)\le\Nge6(s-1,t)+\Nge6(s,t-1)-1$.
\end{thm}

\begin{proof}
By Lemma~\ref{l:window}, every vertex of an $(s,t)$-graph of order $\Nge6(s-1,t)+\Nge6(s,t-1)-1$ has degree
exactly $\Nge6(s-1,t)-1$. Such a graph is
regular of order at least $6$, and so is a regular induced subgraph of itself, which is impossible in $\Rge 6$.
\end{proof}

The same argument does not apply to $\Req 6$, whose members may be regular of order larger than~$6$.

\section{Small values}\label{s:small}

Table~\ref{tab:small} gives $N(s,t)$ for $3\le s\le t\le 6$ and $(s,t)\ne(5,6),(6,6)$ in both families (the values for
$s\le2$ are trivial: $N(1,t)=1$ and $N(2,t)=t$). For comparison the table also lists the classical Ramsey numbers
$R(s,t)$~\cite{Rad}.

\begin{table}[htbp]
\centering
\begin{tabular}{c|cccccccc}
 $(s,t)$ & $(3,3)$ & $(3,4)$ & $(3,5)$ & $(3,6)$ & $(4,4)$ & $(4,5)$ & $(4,6)$ & $(5,5)$\\
 \hline
 $\Nge 6(s,t)$ & 6 & 9 & 11 & 14 & 13 & 16 & 18 & 18\\
 $\Neq 6(s,t)$ & 6 & 9 & 12 & 14 & 18 & 19 & 20 & 26\\
 $R(s,t)$ & 6 & 9 & 14 & 18 & 18 & 25 & 36--40 & 43--46\\
\end{tabular}
\caption{Small values of $N(s,t)$.}
\label{tab:small}
\end{table}

\begin{thm}\label{t:small}
The values in Table~\ref{tab:small} are correct. In particular
\[
 \Nge 6(4,6)=\Nge 6(5,5)=18,\qquad \Neq 6(4,6)=20,\qquad \Neq 6(5,5)=26.
\]
\end{thm}

The proof is an exhaustive enumeration of $\R(n;s,t)$ for every $n$, by canonical augmentation (the canonical
construction path method~\cite{McK98}), with \texttt{nauty}~\cite{MP14} for canonical labelling: the
graphs of order $n+1$ are obtained from those of order $n$ by adding a vertex in every way that creates no forbidden
regular induced subgraph, no $K_s$ and no $\Kbar t$, and accepting the result only if deleting the first vertex of its
canonical labelling gives a graph isomorphic to the parent, children of the same parent with the same canonical form
being kept once. This is a variant of the method of~\cite[Section~5]{DM25}, where a child is accepted if the new vertex
is in the orbit of the last vertex of a canonical labelling. Only the subsets containing the new vertex need to be checked. The enumeration stops at the first order at which
no graph is produced, which is $N(s,t)$ by Lemma~\ref{l:hered}(c). Table~\ref{tab:counts} gives the numbers of graphs
of each order for the four largest cases, whose complete lists (the \emph{catalogues}) are used throughout the rest of
the paper. Section~\ref{s:verify} describes how these counts were checked.

\begin{table}[htbp]
\centering\small
\begin{tabular}{rrrrr}
\toprule
$n$ & $\Rge6(n;4,6)$ & $\Rge6(n;5,5)$ & $\Req6(n;4,6)$ & $\Req6(n;5,5)$ \\
\midrule
 2 & 2 & 2 & 2 & 2\\
 3 & 4 & 4 & 4 & 4\\
 4 & 10 & 11 & 10 & 11\\
 5 & 29 & 32 & 29 & 32\\
 6 & 113 & 138 & 113 & 138\\
 7 & 620 & 858 & 624 & 862\\
 8 & \gfsEight & \gffEight & \efsEight & \effEight\\
 9 & \gfsNine & \gffNine & \efsNine & \effNine\\
10 & \gfsTen & \gffTen & \efsTen & \effTen\\
11 & \gfsEleven & \gffEleven & \efsEleven & \effEleven\\
12 & \gfsTwelve & \gffTwelve & \efsTwelve & \effTwelve\\
13 & \gfsThirteen & \gffThirteen & \efsThirteen & \effThirteen\\
14 & \gfsFourteen & \gffFourteen & \efsFourteen & \effFourteen\\
15 & \gfsFifteen & \gffFifteen & \efsFifteen & \effFifteen\\
16 & \gfsSixteen & \gffSixteen & \efsSixteen & \effSixteen\\
17 & 14 & \gffSeventeen & \efsSeventeen & \effSeventeen\\
18 & 0 & 0 & \efsEighteen & \effEighteen\\
19 & & & 1 & \effNineteen\\
20 & & & 0 & \effTwenty\\
21 & & & & 210\\
22 & & & & 26\\
23 & & & & 6\\
24 & & & & 1\\
25 & & & & 1\\
26 & & & & 0\\
\bottomrule
\end{tabular}
\caption{The number of $(s,t)$-graphs of each order, up to isomorphism, in the four catalogues.}
\label{tab:counts}
\end{table}

We also use the catalogue of $\Rge6(n;5,6)$ for $n\le11$; its counts for $n=2,\dots,11$ are $2$, $4$, $11$, $33$, $143$,
$909$, $\gfsxEight$, $\gfsxNine$, $\gfsxTen$ and $\gfsxEleven$.

Theorems~\ref{t:rec} and~\ref{t:rec1} with Theorem~\ref{t:small} give the starting bounds $\Nge6(5,6)\le 18+18-1=35$ and
$\Neq6(5,6)\le 20+26=46$, and, since $N(6,5)=N(5,6)$, any bound on $N(5,6)$ gives $\Nge6\le 2\Nge6(5,6)-1$ and
$\Neq6\le2\Neq6(5,6)$.

\section{Decomposition at a vertex and compatible rows}\label{s:glue}

Fix a family $\R$ and a target $(s,t)$, and call the members of $\R(n;s,t)$ \emph{witnesses}.

\subsection{Gluing}

\begin{defn}
Let $A$ and $B$ be graphs on disjoint vertex sets, and for each $a\in V(A)$ let $r(a)\subseteq V(B)$. The graph
$\Gamma=\Gamma(A,B,r)$ has vertex set $\{u\}\cup V(A)\cup V(B)$; it contains $A$ and $B$ as induced subgraphs, $u$ is
adjacent to every vertex of $A$ and to no vertex of $B$, and $a\in V(A)$ is adjacent to $b\in V(B)$ if and only if
$b\in r(a)$. We call $r(a)$ the \emph{row} of $a$.
\end{defn}

By Theorem~\ref{t:rec}, every witness $G$ of order $n$ and every vertex $u$ give $G=\Gamma(A,B,r)$ with $A=G[N(u)]$ an
$(s-1,t)$-graph, $B=G[\Nb(u)]$ an $(s,t-1)$-graph, and $r(a)=N(a)\cap\Nb(u)$. Hence, if for every $a+b=n-1$, every $A$ in
the catalogue of $(s-1,t)$-graphs of order $a$ and every $B$ in the catalogue of $(s,t-1)$-graphs of order $b$, no choice
of rows makes $\Gamma(A,B,r)$ a witness, then $N(s,t)\le n$. This is the gluing method of~\cite{MR95}; we use it only for
restricted sets of pairs $(A,B)$ produced by the tests below. We call a choice of the vertex $u$ and of the orders
$(\abs A,\abs B)$ a \emph{split}, and the sets of candidate graphs $A$ and $B$ left for a split by the tests its
\emph{pools}.

Complementing $\Gamma(A,B,r)$ gives $\Gamma(\overline B,\overline A,r')$ for the target $(t,s)$, with $u$ now adjacent to
the old $B$. We say that a split is run \emph{mirrored} when it is run in this complemented form.

\subsection{Admissible rows}

\begin{defn}
Let $B$ be a graph. A set $m\subseteq V(B)$ is an \emph{admissible row} of $B$ (for the target $(s,t)$) if the graph
$B^{+}(m)$ obtained from $B$ by adding a vertex $u$ with no neighbours in $B$ and a vertex $v$ adjacent to $u$ and to
exactly the vertices of $m$, is in $\R(\abs{B}+2;s,t)$. (These are the analogue of the \emph{feasible cones} of~\cite{MR95}.)
\end{defn}

\begin{lemma}\label{l:rows}
If $G=\Gamma(A,B,r)$ is a witness, then every row $r(a)$ is an admissible row of $B$.
\end{lemma}

\begin{proof}
$G[\{u,a\}\cup V(B)]$ is $B^+(r(a))$. It is an induced subgraph of the witness $G$, so it
lies in $\R(\abs B+2;s,t)$ by Lemma~\ref{l:hered}(a).
\end{proof}

So if $B$ is the non-neighbourhood of a vertex of positive degree in a witness, then $B$ has an admissible row; dually
(applying the lemma in $\overline G$), if $A$ is the neighbourhood of a vertex with a non-neighbour, then $\overline A$
has an admissible row for the target $(t,s)$. Computing all admissible rows of a graph is a search
over the $2^{\abs B}$ subsets of $V(B)$, organised as in~\cite[Section~5]{DM25}, where the admissible neighbourhoods of a new vertex are those avoiding a
precomputed list of forbidden patterns: for each set $T\subseteq V(B)$ that, together with $v$ or with $u$ and $v$, could
induce a forbidden regular subgraph, a $K_s$ or a $\Kbar t$, one precomputes the traces $m\cap T$ that would complete it,
and then enumerates the rows avoiding all of them. As in~\cite{DM25}, where the patterns are passed from parent to child,
the rows are built incrementally: an admissible row of $B$ restricts to an admissible row of every induced subgraph, so
the rows of $B$ are obtained from those of $B$ minus its last vertex by adding that vertex or not and testing only the
configurations through it (along the canonical-parent chain when sides are generated, along the vertex order otherwise).

\subsection{Compatible rows}

The pairwise conditions, and the search for sets of pairwise compatible rows, go back to~\cite{GR82,MR95}; to our
knowledge the bound below, the maximum weight of such a set as a bound on $\abs A$ from $B$ alone, is new.
Once $B$ is fixed, each vertex of $A$ needs an admissible row, any two of these rows must be able to coexist, and a row
can be repeated only a limited number of times. So $\abs A$ is at most the largest total weight of a set of pairwise
compatible rows, each weighted by the number of times it can be repeated: a maximum-weight clique in the compatibility
graph of the rows. This is $\kappa(B)$ below.

\begin{defn}
Let $B$ be a graph. Two admissible rows $m,m'$ of $B$ (possibly equal) are \emph{compatible} if, for some $e\in\{0,1\}$,
the graph obtained from $B$ by adding $u$ as above and two vertices $v,v'$ adjacent to $u$, with $N(v)\cap V(B)=m$,
$N(v')\cap V(B)=m'$, and $vv'$ an edge if and only if $e=1$, is a witness (compare conditions K2 and E2 of~\cite{MR95}). For an admissible row $m$ compatible with itself
let $\mu(m)$ be the largest $q$ such that $B$, $u$ and $q$ vertices adjacent to $u$, each with row $m$, and some choice of
edges among them, form a witness; for any other admissible row let $\mu(m)=1$. Finally let
\[
 \kappa(B)=\max\Bigl\{\sum_{m\in C}\mu(m)\st C\text{ a set of pairwise compatible admissible rows of }B\Bigr\},
\]
with $\kappa(B)=0$ if $B$ has no admissible row, and $\kappa'(A)=\kappa(\overline A)$ computed for the target $(t,s)$.
\end{defn}

\begin{lemma}[Compatible rows]\label{l:kappa}
Let $G$ be a witness and $u\in V(G)$, with $A=G[N(u)]$ and $B=G[\Nb(u)]$. Then
\[
 \deg u\le\kappa(B)\qquad\text{and}\qquad\abs{\Nb(u)}\le\kappa'(A).
\]
\end{lemma}

\begin{proof}
The rows of the vertices of $A$ are admissible by Lemma~\ref{l:rows}. For distinct $a,a'\in V(A)$,
$G[\{u,a,a'\}\cup V(B)]$ is the graph in the definition of compatibility with $e$ given by the adjacency of $a$ and $a'$,
so any two rows, equal or not, are compatible. Let $C$ be the set of distinct rows. The vertices of $A$ sharing a row $m$,
together with $u$ and $B$, induce a witness of the kind in the definition of $\mu$, so there are at most $\mu(m)$ of them.
Summing over $C$ gives $\deg u\le\kappa(B)$. The second inequality is the first applied to $\overline G$, a witness for
$(t,s)$, at the vertex $u$, whose non-neighbourhood in $\overline G$ is $\overline A$.
\end{proof}

Requiring every three rows to coexist gives a stronger bound.

\begin{defn}
Admissible rows $m_1,m_2,m_3$ of $B$ (not necessarily distinct) are \emph{jointly realisable} if $B$, $u$ and three
vertices $v_1,v_2,v_3$ adjacent to $u$ with rows $m_1,m_2,m_3$ and some choice of the three edges among them form a
witness. $\kappa_3(B)$ is the largest size of a multiset of admissible rows, each row $m$ used at most $\mu(m)$ times, in
which every two members are compatible and every three are jointly realisable; $\kappa_3'(A)=\kappa_3(\overline A)$ for
the target $(t,s)$.
\end{defn}

\begin{lemma}\label{l:kappa3}
In the setting of Lemma~\ref{l:kappa}, $\deg u\le\kappa_3(B)\le\kappa(B)$ and $\abs{\Nb(u)}\le\kappa_3'(A)\le\kappa'(A)$.
\end{lemma}

\begin{proof}
The rows of the vertices of $A$, with multiplicity, form such a multiset, since any three vertices of $A$ with $u$ and $B$
induce a witness of the required kind with their actual adjacencies.
\end{proof}

For a family and target fixed, write $K(b)$ for the maximum of $\kappa(B)$ over all $(s,t-1)$-graphs $B$ of order $b$,
and $K'(a)$ for the maximum of $\kappa'(A)$ over all $(s-1,t)$-graphs $A$ of order $a$. By Lemma~\ref{l:kappa}, a vertex
of degree $d$ in a witness of order $n$ satisfies
\begin{equation}\label{e:kwin}
 d\le K(n-1-d)\qquad\text{and}\qquad n-1-d\le K'(d).
\end{equation}

The parameters are computed as follows. A program computes, for every graph in a catalogue, its admissible rows, decides
compatibility for every pair of rows, computes $\mu$ by a search over the edges among the repeated vertices, up to a cap at least every threshold used (a
capped value counts as unbounded), and finds
$\kappa$ as a maximum-weight clique in the compatibility graph by branch and bound; $\kappa_3$ is found by a branch and
bound over multisets with the pair and triple tests cached. Graphs with no admissible row have $\kappa=0$ and need no
further work; at the largest orders of the catalogues this removes most graphs (Table~\ref{tab:pools}). The branch and
bound for $\kappa$ also has a node limit; a graph whose search reaches it gets no bound and is kept.

\begin{table}[htbp]
\centering\small
\begin{tabular}{llrrr}
\toprule
family & catalogue (role) & order & graphs & with an admissible row\\
\midrule
$\Rge6$, target $(5,6)$ & $(4,6)$ ($A$) & 16 & \gfsSixteen & \nPoolGeASixteen\\
 & & 17 & 14 & 0\\
 & $(5,5)$ ($B$) & 16 & \gffSixteen & \nPoolGeBSixteen\\
 & & 17 & \gffSeventeen & 0\\
$\Req6$, target $(5,6)$ & $(4,6)$ ($A$) & 18 & \efsEighteen & 425\\
 & & 19 & 1 & 0\\
 & $(5,5)$ ($B$) & 17 & \effSeventeen & \nPoolEqBSeventeen\\
 & & 18 & \effEighteen & \nPoolEqBEighteen\\
 & & 19 & \effNineteen & \nPoolEqBNineteen\\
 & & 20 & \effTwenty & 331\\
 & & 21 & 210 & 29\\
 & & 22 & 26 & 4\\
 & & 23 & 6 & 1\\
 & & 24, 25 & 1, 1 & 0, 0\\
\bottomrule
\end{tabular}
\caption{Graphs with at least one admissible row (for $A$: $\overline A$ has one for the target $(6,5)$).}
\label{tab:pools}
\end{table}

\subsection{The gluing search}

For a pair $(A,B)$ and a \emph{window} $[\ell,h]$ (every degree of the glued graph must lie in $[\ell,h]$), the program \texttt{glue\_mac} decides whether rows $r$ exist such that
$\Gamma(A,B,r)$ is a witness with every degree in $[\ell,h]$. It is a constraint search in which the variables are the
vertices of $A$ and the domain of each is the set of admissible rows of $B$ whose size is consistent with the degree
window. Two tables record which pairs of rows are compatible with the two vertices non-adjacent and adjacent,
respectively. After each assignment the search restores arc consistency~\cite{Mac77} (every remaining row of each vertex of $A$ has a compatible row for every
other vertex of $A$; rows without one are deleted) using the actual adjacencies of $A$
and keeps the degrees of the vertices of $B$ inside the window, and an exact test looks for a forbidden set (a $K_s$, a
$\Kbar t$ or a forbidden regular set) containing the newly assigned vertex. Every forbidden set of the final graph meets
$V(A)$ (sets inside $\{u\}\cup V(B)$ or meeting $A$ in one vertex are excluded by admissibility), and is detected when the
last of its vertices in $A$ is assigned. Hence the search finds exactly the witnesses of the form $\Gamma(A,B,r)$ with
degrees in $[\ell,h]$.

\begin{lemma}[Parents]\label{l:parent}
If $\Gamma(A,B,r)$ is a witness with every degree in $[\ell,h]$ and $X\subseteq V(A)$, then
$\Gamma(A-X,B,r|_{V(A)\setminus X})$ is a witness with every degree in $[\ell-\abs X,h]$.
\end{lemma}

\begin{proof}
It is the induced subgraph on the complement of $X$, and each degree drops by at most $\abs X$.
\end{proof}

So one search of a \emph{parent} $A-X$ against $B$ with the relaxed window, finding nothing, clears every $A$ that
contains it.

\section{The window test}\label{s:window}

The compatibility bound looks only at $B$. The window test looks, for a given degree $d$ of $u$ and a
given range $[\ell,h]$ of all degrees, for a multiset of $d$ rows of $B$ that could be the rows of the vertices of $A$,
and refutes $B$ when there is none. To our knowledge no earlier gluing computation uses tests of this kind, which
refute a side before any gluing.

\subsection{The test}

Fix a family, a target $(s,t)$, integers $d\ge1$ and $\ell\le h$, and a graph $B$. A multiset $M=(M_1,\dots,M_d)$ of $d$
admissible rows of $B$ ($M_i$ the row at position $i$) is \emph{feasible for $(d;\ell,h)$} if
\begin{enumerate}
\item[(W1)] every two positions carry compatible rows (compatible with their two vertices adjacent or non-adjacent; a row
used twice is compatible with itself);
\item[(W2)] each row $m$ is used at most $\mu(m)$ times;
\item[(W3)] every three positions carry jointly realisable rows, for a choice of the edges allowed by (W1);
\item[(W4)] for every $b\in V(B)$, $\ell\le\deg_B(b)+\abs{\{i\st b\in M_i\}}\le h$;
\item[(W5)] the total size $\Sigma=\sum_i\abs{M_i}$ satisfies $d(\ell-d)\le\Sigma\le d(h-1)$;
\item[(W6)] for every pair $(p,q)$ with $d\ge N(p,q)$, where $p\le s-1$ and $q\le t$, there are $p$ positions whose rows
pass the tests for a $K_p$ (every pair compatible with the edge present, every triple jointly realisable with all three
edges present), or $q$ positions whose rows pass the tests for a $\Kbar q$ (the same with edges absent). These are necessary
conditions only: for $p\ge4$ they do not require the $p$ rows to be realisable together.
\end{enumerate}
The \emph{window test} $\win{d}{\ell}{h}$ applied to $B$ \emph{refutes} $B$ if no feasible multiset exists, and
\emph{passes} it otherwise. A variant replaces the interval $[\ell,h]$ in (W4) by a set $D$ of allowed degrees.

\begin{lemma}[Soundness]\label{l:wsound}
Let $G=\Gamma(A,B,r)$ be a witness in which every degree lies in $[\ell,h]$ (respectively in $D$), and let
$d=\abs{A}=\deg u$. Then the rows of the vertices of $A$ form a feasible multiset for $(d;\ell,h)$ (respectively for $D$).
In particular the window test passes $B$.
\end{lemma}

\begin{proof}
(W1)--(W3) hold as in the proofs of Lemmas~\ref{l:kappa} and~\ref{l:kappa3}, the edges in (W3) being the actual edges of
$A$. For $b\in V(B)$, $\deg_G(b)=\deg_B(b)+\abs{\{a\st b\in r(a)\}}$, giving (W4). For $a\in V(A)$,
$\deg_G(a)=1+\abs{r(a)}+\deg_A(a)$ with $0\le\deg_A(a)\le d-1$, so $\ell-d\le\abs{r(a)}\le h-1$; summing gives (W5). For
(W6), $A$ is an $(s-1,t)$-graph of order $d$ (Theorem~\ref{t:rec}); since $A\in\R$ and $d\ge N(p,q)$, $A$ contains a
$K_p$ or a $\Kbar q$, and the rows of its vertices are realised as such with the actual edges.
\end{proof}

The program \texttt{pool\_filter} implements the test as a branch-and-bound search over multisets. Depending on the run,
it uses all or some of (W1)--(W6), together with bounds that follow from them (a weighted colouring bound from
(W1)--(W2), and capacity and coverage bounds from (W4)--(W5)); some runs also require every four positions to be jointly
realisable, or bound the degree of each vertex of $A$ by the edges its row allows to the other rows, both necessary for
the same reason. Using fewer conditions can only turn a refutation into a pass, so every refutation reported by any
version is sound. The search has a node limit, a cap on the number of partial multisets it examines; a graph for which the limit is
reached is treated as passed. Condition
(W6), applied once to all admissible rows before the search (the \emph{root structure check}), is most effective for
large $d$. For the target $(6,6)$ the following observation, applied to triples of pairwise non-adjacent vertices of $A$,
is a cheap first filter.

\begin{lemma}\label{l:k33}
Let $G\in\R$, let $u\in V(G)$, and let $a_1,a_2,a_3\in N(u)$ be pairwise non-adjacent. Then the common neighbourhood
of $a_1,a_2,a_3$ in $\Nb(u)$ is a clique, and so has at most $5$ vertices.
\end{lemma}

\begin{proof}
If two common neighbours $b_1,b_2\in\Nb(u)$ were non-adjacent, then $u,b_1,b_2$ would be pairwise non-adjacent and each
adjacent to all of $a_1,a_2,a_3$, so these six vertices would induce $K_{3,3}$, which is $3$-regular.
\end{proof}

\subsection{Restriction}

The key property of the window test is that refutations pass to larger graphs. This is what lets the test prune the
generation of sides, which we believe to be new; the corresponding principle for glued configurations is in~\cite{MR95}.

\begin{lemma}[Restriction]\label{l:restrict}
Let $G=\Gamma(A,B,r)$ be a witness with every degree in $[\ell,h]$, $d=\abs A$, and let $Y\subseteq V(B)$. Then
$\win{d}{\ell-\abs Y}{h}$ passes $B-Y$.
\end{lemma}

\begin{proof}
$G-Y=\Gamma(A,B-Y,r')$ with $r'(a)=r(a)\setminus Y$ is an induced subgraph of $G$, hence a witness, $u$ still has degree
$d$, and every degree of $G-Y$ lies in $[\ell-\abs Y,h]$. Apply Lemma~\ref{l:wsound}.
\end{proof}

Equivalently: if $\win{d}{\ell-j}{h}$ refutes some induced subgraph of $B$ of order $\abs B-j$, then no witness with all
degrees in $[\ell,h]$ has a vertex of degree $d$ whose non-neighbourhood is $B$. We use this in two ways: to screen a pool
of order $b$ by looking up the one-vertex deletions of each graph in the list of graphs of order $b-1$ passed by
$\win d{\ell-1}h$ (the \emph{deletion screen}), and to prune a generation process: when the possible non-neighbourhoods
are generated by canonical augmentation (every graph from its canonical parent, an induced subgraph), a graph refuted at
some order need not be extended, since every descendant contains it. Applied to $\overline G$, the same holds for
neighbourhoods.

\subsection{Vertex-by-vertex searches}

A few candidate sides survive every window test. For such a neighbourhood $A$ we search directly: starting from $u+A$
(a vertex $u$ joined to $A$), vertices non-adjacent to $u$ are added one at a time in every possible way, every graph
produced being a witness, with every degree kept within the bounds that hold for the target; the graphs of order $m$ produced form
\emph{level} $m$, and each level is reduced to isomorphism classes with $u$ fixed. The non-neighbourhood of $u$ in a witness of order $n$ with $N(u)=A$ is reached at
level $n$, so a level that is empty proves that no such witness exists. The same search applies to a non-neighbourhood
$B$ in the complement. These searches use neither the window test nor the compatibility values.

\section{\texorpdfstring{The order-$19$ $(5,6)$-graphs and $\Nge6(5,6)=20$}{The order-19 (5,6)-graphs and N(5,6) = 20}}\label{s:19}

In Sections~\ref{s:19} to~\ref{s:29} the family is $\R=\Rge6$. In Sections~\ref{s:19} and~\ref{s:18} the target is
$(5,6)$, so $A$ ranges over the $(4,6)$-graphs and $B$ over the $(5,5)$-graphs, and $\Nge6(4,6)=\Nge6(5,5)=18$.

\subsection{The compatibility values}

\begin{lemma}\label{l:geK}
For the family $\Rge6$ and the target $(5,6)$:
\begin{enumerate}
\item[(a)] $K(17)=0$ and $K(16)=2$; exactly $30$ order-$16$ graphs $B$ have $\kappa(B)\ge2$;
\item[(b)] $K'(17)=0$, $K'(16)=2$ and $K'(15)=3$; exactly $7$ order-$16$ graphs $A$ have $\kappa'(A)\ge2$ and $189$
order-$15$ graphs have $\kappa'(A)\ge3$;
\item[(c)] exactly $260$ order-$14$ graphs $A$ have $\kappa_3'(A)\ge4$;
\item[(d)] of the $\gfsThirteen$ order-$13$ graphs $A$, exactly $\nKfiveThirteen$ have $\kappa'(A)=5$, exactly
$\nKsixThirteen$ have $\kappa'(A)\ge6$ and $\kappa_3'(A)\ge5$, and every other one has $\kappa'(A)\le4$ or $\kappa_3'(A)\le4$.
\end{enumerate}
\end{lemma}

\begin{proof}[Computation]
By the compatibility programs over the graphs with an admissible row of the complete catalogues. The values in (a) and
(b) were also confirmed by gluing: the splits $(3,16)$, $(16,3)$ and $(15,4)$ at order $20$ over the complete catalogues
give no witness. This confirms the consequences of $K(16)\le2$, $K'(16)\le2$ and $K'(15)\le3$ used below (no witness of
order $20$ has such a vertex), though not the values of $\kappa$ themselves, which are upper bounds.
\end{proof}

\subsection{\texorpdfstring{Pools of non-neighbourhoods of orders $12$ to $15$}{Pools of non-neighbourhoods of orders 12 to 15}}

The $(5,5)$ catalogues of orders $13$--$15$ are too large to store. The non-neighbourhoods needed below are generated
instead, using the following consequence of Lemma~\ref{l:kappa}.

\begin{lemma}\label{l:kher}
Let $G$ be a witness, $u$ a vertex of degree $d$ and $B=G[\Nb(u)]$. Then $\kappa(B')\ge d$ for every induced subgraph $B'$
of $B$.
\end{lemma}

\begin{proof}
$G-(V(B)\setminus V(B'))$ is a witness in which $u$ has degree $d$ and non-neighbourhood $B'$.
\end{proof}

All $\gffEleven$ order-$11$ $(5,5)$-graphs were extended by canonical augmentation to order $15$, a graph of order $12$ or
more being discarded (not extended) if $\kappa<3$, and graphs of order $m\in\{12,\dots,15\}$ being kept if $\kappa\ge18-m$.
By Lemma~\ref{l:kher}, and since a graph is generated from its canonical parent only, which is an induced subgraph, this
produces every $(5,5)$-graph $B$ of order $m\in\{12,\dots,15\}$ that can be the non-neighbourhood of a vertex of degree
$d=18-m\ge3$ in a witness of order $19$.

\subsection{\texorpdfstring{The order-$19$ witnesses}{The order-19 witnesses}}

\begin{thm}\label{t:19}
There are exactly $324$ witnesses of order $19$.
\end{thm}

\begin{proof}
Let $G$ be a witness of order $19$, with minimum degree $\delta$ and maximum degree $\Delta$. A vertex of degree $d$ has
$18-d$ non-neighbours. By Theorem~\ref{t:small}, $1\le d\le17$; by Lemma~\ref{l:geK}, $d=1$ is impossible ($K(17)=0$) and
so is $d=17$ ($K'(17)=0$). So $2\le\delta\le\Delta\le16$. Every such graph falls into at least one of the following cases:
\begin{enumerate}
\item $\Delta\ge13$: split at a vertex of degree $\Delta$, all degrees in $[2,\Delta]$;
\item $\Delta\le12$, $\delta\le5$: split at a vertex of degree $\delta$, all degrees in $[\delta,12]$;
\item $\delta\ge6$, $\Delta=12$: split at a vertex of degree $12$, all degrees in $[6,12]$;
\item $\delta=6$, $\Delta\le11$: split at a vertex of degree $6$, all degrees in $[6,11]$;
\item $\delta\ge7$, $\Delta=11$: split at a vertex of degree $11$, all degrees in $[7,11]$;
\item $7\le\delta\le9$, $\Delta\le10$: split at a vertex of degree $\delta$, all degrees in $[\delta,10]$.
\end{enumerate}
Indeed, if $\Delta\le12$ then either $\delta\le5$ (case 2) or $\delta\ge6$; then $\Delta=12$ is case 3, $\delta=6$ is case
4, and if $\delta\ge7$ then $\Delta=11$ is case 5 and $\Delta\le10$ is case 6, except $\delta=\Delta=10$, where $G$ would
be regular.

Table~\ref{tab:n19} lists, for each case, the pools of neighbourhoods $A$ and non-neighbourhoods $B$ that remain after
the tests of Sections~\ref{s:glue} and~\ref{s:window}, and the result of gluing every pair with \texttt{glue\_mac}. The $A$
pools of the maximum-degree splits come from Lemma~\ref{l:geK}: a vertex of degree $\Delta$ has $18-\Delta$
non-neighbours, so its neighbourhood $A$ has $\kappa'(A)\ge18-\Delta$ and $\kappa_3'(A)\ge18-\Delta$. The $B$ pools of
the minimum-degree splits $\delta\le4$ have $\kappa(B)\ge\delta$. In every other row each graph of the pool was passed by
the window test for the split's degree and window (Lemma~\ref{l:wsound}), after the deletion screen where stated
(Lemma~\ref{l:restrict}). Rows marked ``mirrored'' are run in the complement.

\begin{table}[htbp]\centering\small
\begin{tabular}{>{\raggedright\arraybackslash}p{2.6cm}>{\raggedright\arraybackslash}p{1.6cm}>{\raggedright\arraybackslash}p{6.6cm}r}
\toprule
case & window & pools & witnesses\\
\midrule
$\Delta=16$ & $[2,16]$ & $7$ order-$16$ $A$ with $\kappa'\ge2$ $\times$ $2$ order-$2$ $B$ & $9$\\
$\Delta=15$ & $[2,15]$ & $189$ order-$15$ $A$ with $\kappa'\ge3$ $\times$ $4$ order-$3$ $B$ & $50$\\
$\Delta=14$ & $[2,14]$ & $260$ order-$14$ $A$ with $\kappa_3'\ge4$ $\times$ $11$ order-$4$ $B$ & $99$\\
$\Delta=13$ & $[2,13]$ & order-$13$ $A$: $\nKsixThirteen$ with $\kappa'\ge6$, $\kappa_3'\ge5$, and $\nKfiveThirteen$ with
$\kappa'=5$; $\times$ $32$ order-$5$ $B$ & $120$\\
\midrule
$\delta=2$ & $[2,12]$ & $2$ order-$2$ $A$ $\times$ $30$ order-$16$ $B$ with $\kappa\ge2$ & $11$\\
$\delta=3$ & $[3,12]$ & $4$ $A$ $\times$ $\nHsevenB$ order-$15$ $B$ with $\kappa\ge3$ & $24$\\
$\delta=4$ & $[4,12]$ & $10$ $A$ $\times$ $\nHeightB$ order-$14$ $B$ with $\kappa\ge4$ & $11$\\
$\delta=5$ & $[5,12]$ & $29$ $A$ $\times$ $\nHnineB$ order-$13$ $B$ passing $\win5 5{12}$ & $0$\\
\midrule
$\Delta=12$, $\delta\ge6$ & $[6,12]$, mirrored & $\nHtenA$ order-$12$ $A$ passing $\win 6 6{12}$ (complement) $\times$
$138$ order-$6$ $B$ & $0$\\
$\delta=6$ & $[6,11]$ & $113$ $A$ $\times$ $\nHelevenB$ order-$12$ $B$: deletion screen with $\win65{11}$, then
$\win66{11}$ & $0$\\
$\Delta=11$, $\delta\ge7$ & $[7,11]$, mirrored & $\nHtwelveA$ order-$11$ $A$ passing $\win77{11}$ (complement) $\times$
$858$ order-$7$ $B$ & $0$\\
$\delta=7$ & $[7,10]$ & $620$ $A$ $\times$ $\nHthirteenB$ order-$11$ $B$ passing $\win77{10}$ & $0$\\
$\delta=8$ & $[8,10]$ & $\gfsEight$ $A$ $\times$ $\nHfourteenB$ order-$10$ $B$ passing $\win88{10}$ & $0$\\
$\delta=9$ & $[9,10]$ & $\nHfifteenA$ order-$9$ $A$ passing $\win98{9}$ (complement) $\times$ $\nHfifteenB$ order-$9$ $B$
passing $\win99{10}$ & $0$\\
\bottomrule
\end{tabular}
\caption{The cases for order $19$. ``Witnesses'' is the number of non-isomorphic witnesses found in the row. In the first
group each witness is counted in the row of its maximum degree; the $\Delta=13$ row is the union of its two parts ($42$ and
$86$ witnesses, $8$ found by both).}
\label{tab:n19}
\end{table}

The witnesses found are $9+50+99+120=278$ with $\Delta\ge13$ and $11+24+11=46$ with $\Delta\le12$, together $324$
non-isomorphic graphs, all verified to be witnesses by direct check. Every witness of order $19$ falls into one of the
rows, so these are all of them.
\end{proof}

A second proof of Theorem~\ref{t:19}, sharing no computation with the first (it uses none of the order-$19$
compatibility values, window screens or gluing runs above), follows from Theorem~\ref{t:18} below: every witness of order $19$ is a one-vertex extension of a witness of order $18$, and
extending every one of the $\nGsix$ witnesses of order $18$ by one vertex in every possible way (with no canonicity or degree filter) gives exactly the $324$ graphs, up to isomorphism. Conversely, every one-vertex
deletion of the $324$ ($\nDelNineteen$ deletions, $\nDelNineteenDistinct$ up to isomorphism) is in the order-$18$ list.
Theorem~\ref{t:18} does not depend on Theorem~\ref{t:19} (Section~\ref{s:18}).

\begin{thm}\label{t:n56ge}
$\Nge6(5,6)=20$.
\end{thm}

\begin{proof}
Every witness of order $20$ contains a witness of order $19$ (Lemma~\ref{l:hered}(a)), so is a one-vertex extension of one
of the $324$ graphs. Extending each of the $324$ by one vertex in every possible way gives no witness of order $20$. Hence
$\Nge6(5,6)\le20$, and the $324$ graphs give $\Nge6(5,6)\ge20$. As a control, the same extension program applied to the
$\nDelNineteenDistinct$ non-isomorphic one-vertex deletions of the $324$ returns exactly the $324$.
\end{proof}

\begin{cor}\label{c:324}
None of the $324$ graphs $A$ of Theorem~\ref{t:19} has an admissible row for the target $(6,6)$ in the role of a
neighbourhood (that is, $\overline A$ has none for the target $(6,6)$). Consequently, in a $(6,6)$-graph of order
$n\ge21$ every vertex has degree in $[\,n-19,\;18\,]$; for $n=21$, in $[2,18]$.
\end{cor}

\begin{proof}
The first statement was checked by computer for each of the $324$. For the second: by Theorems~\ref{t:rec}
and~\ref{t:n56ge}, every degree is at most $19$ and every non-neighbourhood has at most $19$ vertices. A vertex of degree
$19$ has as neighbourhood a $(5,6)$-graph $A$ of order $19$, one of the $324$, and at least one non-neighbour since
$n\ge21$, contradicting Lemma~\ref{l:rows} applied in $\overline G$ (the row of a non-neighbour would be an admissible row
of $\overline A$). Applying this to the complement excludes $19$ non-neighbours.
\end{proof}

\section{\texorpdfstring{The order-$18$ $(5,6)$-graphs}{The order-18 (5,6)-graphs}}\label{s:18}

\begin{thm}\label{t:18}
There are exactly $\nGsix$ witnesses of order $18$ (for $\Rge6$ and the target $(5,6)$).
\end{thm}

Let $G$ be a witness of order $18$ with minimum degree $\delta$ and maximum degree $\Delta$; a vertex of degree $d$ has
$17-d$ non-neighbours, and $0\le\delta\le\Delta\le17$ by Theorem~\ref{t:small}. We classify by $(\delta,\Delta)$, as in
Table~\ref{tab:n18}: every pair $(\delta,\Delta)$ falls into at least one row. For each row we split at a vertex of the
extreme degree named in the row and find every witness of the row; the rows are then merged.

\begin{table}[htbp]\centering\footnotesize
\newcommand{\stk}[1]{\begin{tabular}[t]{@{}r@{}}#1\end{tabular}}
\begin{tabular}{>{\raggedright\arraybackslash}p{2.3cm}>{\raggedright\arraybackslash}p{7.4cm}rr}
\toprule
class & method; $A\times B$ glued & pairs & witnesses\\
\midrule
$\delta\le1$ & construction (below) & -- & $\nGfourA$\\
$\delta\ge2$, $\Delta=14,15,16,17$ & split at a vertex of degree $\Delta$, window $[0,\Delta]$, mirrored: $A$ the order-$\Delta$
$(4,6)$-graphs with $\kappa'(A)\ge17-\Delta$, every $B$ of order $17-\Delta$; $\tsixAfourteen\times4$, $\tsixAfifteen\times2$,
$\nPoolGeASixteen\times1$ ($\Delta=14,15,16$); for $\Delta=17$, $B$ is empty and the
witnesses are the $14$ order-$17$ $(4,6)$-graphs with a vertex joined to all of them &
\stk{$\tsixPfourteen$\\ $\tsixPfifteen$\\ $\tsixPsixteen$\\ --} & \stk{$\tsixWfourteen$\\ $\tsixWfifteen$\\ $\tsixWsixteen$\\ $14$}\\
$\delta\ge2$, $\Delta=13$ & split at a vertex of degree $13$, mirrored: all order-$13$ $A$ with
$\kappa'(A)\ge4$ through $\win44{15}$ (complement), glued to the $11$ order-$4$ $B$; $\tsixAthirteen$ of
$\gfsThirteen\times11$ & $\tsixPthirteen$ & $\nGDthree$\\
$\delta\ge2$, $\Delta=12$ & the same with all order-$12$ $A$, $\win55{15}$, the $32$ order-$5$ $B$; $\tsixAtwelve$ of
$\gfsTwelve\times32$ & $\tsixPtwelve$ & $\nGDtwo$\\
$\delta\ge2$, $\Delta=11$ & the same with all order-$11$ $A$, $\win66{15}$, the $138$ order-$6$ $B$; $\tsixAeleven$ of
$\gfsEleven\times138$ & $\tsixPeleven$ & $\nGDone$\\
$\delta=2,3,4,5$, $\Delta\le10$ & split at a vertex of degree $\delta$: every $A$ of order $\delta$; the $B$ of order
$17-\delta$ generated from all $\gffEleven$ order-$11$ $(5,5)$-graphs with the window test applied at every order from
$16-\delta$; $2\times\tsixBdtwo$, $4\times\tsixBdthree$, $10\times\tsixBdfour$, $29\times\tsixBdfive$ &
\stk{$\tsixPdtwo$\\ $\tsixPdthree$\\ $\tsixPdfour$\\ $\tsixPdfive$} &
\stk{$\nGfourGtwo$\\ $\nGfourGthree$\\ $\nGfourGfour$\\ $13$}\\
$\delta=6,7,8$, $\Delta\le10$ & split at a vertex of degree $\delta$: every $B$ of order $17-\delta$ through
$\win\delta\delta{10}$, glued to every $A$ of order $\delta$; $113\times\tsixBdsix$ of $\gffEleven$, $620\times\tsixBdseven$ of
$\gffTen$, $\gfsEight\times\tsixBdeight$ of $\gffNine$ &
\stk{$\tsixPdsix$\\ $\tsixPdseven$\\ $\tsixPdeight$} & $0$\\
$\delta=9$, $\Delta=10$ & split at a vertex of degree $9$: $A$ of order $9$ through $\win 87 8$ (complement), every $B$ of
order $8$ through $\win99{10}$; $\tsixAdnine$ of $\gfsNine\times\tsixBdnine$ of $\gffEight$ & $\tsixPdnine$ & $0$\\
$\delta\ge2$, $\Delta\le8$ & splits at a vertex of degree $\Delta$ ($\Delta=6,7,8$) and an extension with all degrees at most
$5$; $\Delta=8$: $\gfsEight\times\tsixBDeight$ of $\gffNine$; $\Delta=6,7$: none passed the screen & $\tsixPDeight$ & $0$\\
\bottomrule
\end{tabular}
\caption{The classes for order $18$ ($\delta=\Delta$ is impossible: a regular graph is a regular induced subgraph of
itself).}
\label{tab:n18}
\end{table}

\paragraph{Minimum degree $0$ or $1$.} These are constructed with no search. If $v$ has degree $0$, then $G-v$ is any
order-$17$ $(5,5)$-graph ($G-v$ has no $\Kbar5$, else with $v$ a $\Kbar6$; a regular set through $v$ is independent), and
every such graph gives a witness. If $v$ has degree $1$, with neighbour $w$, then $G-\{v,w\}$ is an order-$16$
$(5,5)$-graph $B$ and the row of $w$ is an admissible row of $B$ (Lemma~\ref{l:rows}); conversely every pair of an
order-$16$ $(5,5)$-graph and an admissible row gives a witness. All $\nGfourA$ resulting graphs were checked directly.

\paragraph{Maximum degree $14$ to $17$.} The vertex of degree $\Delta$ has $17-\Delta\le3$ non-neighbours, so its
neighbourhood $A$ has $\kappa'(A)\ge17-\Delta$ (Lemma~\ref{l:kappa}), and every $B$ of order $17-\Delta$ is glued with
\texttt{glue\_mac} to every such $A$. The classes have $\nGthreeFourteen$, $\nGthreeFifteen$, $\nGthreeSixteen$ and $14$
witnesses for $\Delta=14,15,16,17$, of which $\nGthreeMinOne$ have $\delta\le1$ and are in the first class.

\paragraph{Maximum degree $11$ to $13$.} The vertex $u$ of degree $\Delta$ has $17-\Delta\in\{4,5,6\}$ non-neighbours. Run
mirrored, the complement of every order-$\Delta$ $(4,6)$-graph is screened by the window test with $17-\Delta$ positions
and every degree in $[17-\Delta,15]$ (every degree of $G$ lies in $[\delta,\Delta]\subseteq[2,\Delta]$), and every graph
passed (or left undecided at the node limit) is glued exactly to every $B$ of order $17-\Delta$. For $\Delta=13$ the
screen is preceded by the compatibility bound $\kappa'(A)\ge4$, computed for every order-$13$ graph.

\paragraph{Maximum degree at most $10$.} For $\delta\in\{6,7,8\}$ the non-neighbourhoods have order $11$, $10$ or $9$ and
are taken from the catalogues; for $\delta=2,\dots,5$ they have order $12$ to $15$ and are generated from the order-$11$
$(5,5)$-graphs by canonical augmentation, the window test $\win{\delta}{\cdot}{10}$ being applied at every order from $16-\delta$ and a
refuted graph not extended (Lemma~\ref{l:restrict}). Every graph left is glued exactly to every $A$ of order $\delta$. For
$\Delta\le8$ no witness exists: $\Delta\le5$ by an extension with every degree capped at $5$, which dies at order $15$, and
$\Delta=6,7,8$ by splits at a vertex of degree $\Delta$ with every order-$(17-\Delta)$ $B$ through $\win\Delta2\Delta$,
the survivors glued.

\begin{proof}[Proof of Theorem~\ref{t:18}]
The rows of Table~\ref{tab:n18} cover every pair $(\delta,\Delta)$. The list of each row was checked to consist of
witnesses with the degree bounds of its row and restricted to its class (so the $\nGthreeMinOne$ graphs with $\delta\le1$
found by the rows $\Delta=14,\dots,17$ are counted in the first row only). The rows overlap only where no witness exists
(the row $\delta\ge2$, $\Delta\le8$ and the rows $\delta=2,\dots,8$), so the lists are pairwise disjoint, and their union
has $\nGsix$ graphs.
\end{proof}

The window screens of these computations were checked by samples (Section~\ref{s:verify}): for each class, $\nDtenSample$
graphs refuted by the window test, glued with no window test, give no witness (for $\delta=9$ all $\gffEight$ order-$8$
non-neighbourhoods were glued); and for the classes with
$\delta=2,\dots,5$, starting from $\nDtwelveSeeds$ order-$11$ graphs, extension with no window test followed by gluing gives the same
witnesses as the route with the test.

The complete lists of orders $18$ and $19$ also give the graphs of order $20$ with the largest degrees.

\begin{cor}\label{c:n20top}
Exactly $324$ graphs in $\Rge6(20)$ have maximum degree $19$, and exactly $\nSnineteen$ have maximum degree $18$; by
complementation, the same numbers have minimum degree $0$ and $1$.
\end{cor}

\begin{proof}
If $u$ has degree $19$ in $G\in\Rge6(20)$, then $W=G-u=G[N(u)]$ is a $(5,6)$-graph of order $19$ by
Theorem~\ref{t:rec}. Conversely, for each such $W$, adding a vertex joined to all of $W$ gives a graph in $\Rge6(20)$: a
regular induced subgraph containing the new vertex is complete, and $W$ has no $K_5$. So these graphs correspond
one-to-one to the $324$ graphs of Theorem~\ref{t:324}. If $u$ has degree $18$, then $G[N(u)]$ is one of the $\nGsix$
graphs of Theorem~\ref{t:18}, and $u$ has one non-neighbour. For each of them we added a vertex $u$ joined to all of it,
then one more vertex in every way, and kept the graphs in $\Rge6(20)$ with maximum degree $18$: $\nSnineteen$ up to
isomorphism.
\end{proof}

These $\nSnineteen$ graphs include all $\nSnineteenPool$ graphs with maximum degree $18$ among the $\nDMtwenty$ graphs in
$\Rge6(20)$ of~\cite{DM25} (a sample of which is available at~\cite{DM}), and $\nSnineteenNew$ graphs not among them; so
that set is not complete at maximum degree $18$.

\section{\texorpdfstring{Degrees in $(6,6)$-graphs of order at least $21$}{Degrees in (6,6)-graphs of order at least 21}}\label{s:range}

In this section and the next the target is $(6,6)$.

\begin{thm}\label{t:s18}
Every degree of a $(6,6)$-graph of order $21$ lies in $[3,17]$.
\end{thm}

\begin{proof}
By Corollary~\ref{c:324} every degree lies in $[2,18]$, and by complementing it suffices to exclude degree $18$. A vertex
$u$ of degree $18$ has as neighbourhood an order-$18$ $(5,6)$-graph, one of the $\nGsix$ of Theorem~\ref{t:18}, and two
non-neighbours. Every one of the $\nGsix$ graphs was extended, with $u$ joined to it, by two vertices non-adjacent to $u$
in every possible way: no $(6,6)$-graph of order $21$ results. (The extensions were made by the extension program of
Section~\ref{s:small} with the canonicity filter switched off, or, for some classes, by \texttt{glue\_mac} with the two
non-neighbours as one side; Section~\ref{s:verify} describes how they were checked.)
\end{proof}

\begin{lemma}[Global range]\label{l:range}
Let $G$ be a $(6,6)$-graph of order $n\ge21$. Then every vertex has at most $17$ neighbours and at most $17$
non-neighbours, so every degree lies in $[\,n-18,\,17\,]$.
\end{lemma}

\begin{proof}
If $x$ had $18$ neighbours, these, $x$ and any two further vertices would induce a $(6,6)$-graph of order $21$ in which $x$
has degree at least $18$, against Theorem~\ref{t:s18}. Apply the same to $\overline G$.
\end{proof}

As in the proof of Theorem~\ref{t:rec1}, this already gives $\Nge6\le35$: a $(6,6)$-graph of order $35$ would be
$17$-regular.

\section{\texorpdfstring{$\Nge6\le29$}{N>=6 <= 29}}\label{s:29}

\begin{defn}
For integers $L$, $d\ge0$ and a graph $X$ of order $m$, let $\mathcal P_L(d,X)$ be the statement that $X$ has an \emph{$L$-extension of degree $d$}: there is a $(6,6)$-graph $H$ with
$V(H)=V(X)\cup\{w\}\cup V(A)$ (disjoint), $\abs{A}=d$, $H[V(X)]=X$, $N_H(w)=V(A)$, and every degree of $H$ in
$[\,m+d+1-L,\;L-1\,]$.
\end{defn}

Here $L$ bounds the degrees of a larger graph: if a $(6,6)$-graph of order $n$ has every degree in $[n-L,L-1]$ (no vertex
has $L$ neighbours or $L$ non-neighbours), then deleting the vertices outside $X$, $w$ and $N(w)$ leaves an $L$-extension
(Lemma~\ref{l:any}). By Lemma~\ref{l:range} we may take $L=18$ for $n\ge21$.
By Lemma~\ref{l:wsound}, the window test $\win{d}{m+d+1-L}{L-1}$ passing $X$ is a necessary condition for $\mathcal P_L(d,X)$; we
write \emph{case $d$} for the test with $L=18$.

\begin{lemma}[Any vertex]\label{l:any}
Let $W$ be a $(6,6)$-graph of order $n$ in which every vertex has at most $L-1$ neighbours and at most $L-1$
non-neighbours, let $w$ be any vertex, $d=\deg w$, $B=W[\Nb(w)]$ and $X\subseteq V(B)$. Then
$\mathcal P_L(d,W[X])$ holds, and $B$ is a $(6,5)$-graph.
\end{lemma}

\begin{proof}
$H=W[X\cup\{w\}\cup N(w)]$ is a $(6,6)$-graph with $N_H(w)=N_W(w)$ and $w$ not adjacent to $X$. It omits the
$n-1-d-m$ vertices of $V(B)\setminus X$ ($m=\abs{X}$), so every degree of $H$ is at least $(n-L)-(n-1-d-m)=m+d+1-L$ and at
most $L-1$. A $\Kbar5$ in $B$ together with $w$ would be a $\Kbar6$.
\end{proof}

\begin{lemma}[Heredity and nesting]\label{l:hn}
(i) If $\mathcal P_L(d,X)$ holds and $X'$ is an induced subgraph of $X$, then $\mathcal P_L(d,X')$ holds. (ii) If
$\mathcal P_L(d,X)$ holds and $0\le d'\le d$, then $\mathcal P_L(d',X)$ holds. Consequently a refutation of
$\mathcal P_L(d,X)$ refutes $\mathcal P_L(d'',X'')$ for every $d''\ge d$
and every $X''$ containing $X$ as an induced subgraph.
\end{lemma}

\begin{proof}
(i) $H'=H-(V(X)\setminus V(X'))$ is a $(6,6)$-graph with $N_{H'}(w)=V(A)$; every degree falls by at most
$\abs{X}-\abs{X'}$, as does the lower bound, and $\deg w=d$ is unchanged. (ii) Delete $d-d'$ vertices of $A$: every degree
other than that of $w$ falls by at most $d-d'$, as does the lower bound; $\deg w=d'$, and $d'\ge m+d'+1-L$ because
$d\ge m+d+1-L$ held in $H$.
\end{proof}

\begin{thm}\label{t:29}
There is no $(6,6)$-graph of order $29$. Hence $\Nge6\le29$.
\end{thm}

\begin{proof}[Reduction]
Let $W$ be a $(6,6)$-graph of order $29$. By Lemma~\ref{l:range} every degree of $W$ and of $\overline W$ lies in
$[11,17]$. The degree sum is even and $29$ is odd, so not every degree is odd: some vertex has degree $12$, $14$ or $16$.
Replacing $W$ by $\overline W$ if necessary ($t\mapsto28-t$ exchanges $12$ and $16$), some vertex $w$ has degree
$d\in\{14,16\}$, and $B=W[\Nb(w)]$ is a $(6,5)$-graph of order $28-d\in\{14,12\}$ for which $\mathcal P_{18}(d,B)$ holds
(Lemma~\ref{l:any} with $L=18$, $X=B$). So it suffices to show:
\begin{enumerate}
\item[(C14)] $\mathcal P_{18}(14,X)$ fails for every $(6,5)$-graph $X$ of order $14$;
\item[(C16)] $\mathcal P_{18}(16,X)$ fails for every $(6,5)$-graph $X$ of order $12$.
\end{enumerate}
\end{proof}

\paragraph{The computation.} Every $(6,5)$-graph of order $12$ or $14$ contains one of order $11$, and we generate from all
$\gfsxEleven$ order-$11$ $(6,5)$-graphs (the complements of the order-$11$ $(5,6)$-graphs of Section~\ref{s:small}) by
canonical augmentation, testing case $14$ at every order $m$ by the window test $\win{d}{m+d-17}{17}$, and case $16$ at
order $12$ (the end check below) where case $14$ is not refuted. A graph for which case $14$ is refuted is not extended (it is \emph{cut}): by
Lemma~\ref{l:hn} case $16$ is then refuted too, and both are refuted for every descendant. A graph is also cut when its
compatibility value is below $14$: if $\mathcal P_{18}(d,X'')$ held for a descendant $X''$ and some $d\ge14$, then
$\mathcal P_{18}(d,X)$ would hold by Lemma~\ref{l:hn}(i), and Lemma~\ref{l:kappa}, applied to the graph $H$ at $w$, would
give $\kappa(X)\ge d\ge14$ (as in Lemma~\ref{l:kher}). Every graph reached at order $12$ must have case $16$ refuted (the
\emph{end check} of case $16$), and every graph reached at order $14$ case $14$ refuted. If no end check remains open,
(C14) and (C16) hold: a $(6,5)$-graph $X$ of order $12$ or $14$ either has a cut ancestor on its canonical-parent chain, or
is generated and end-checked. Every refutation and every cut was written to a \emph{record} (the
graph, its order, the case and the reason), so that the computation can be checked afterwards (Section~\ref{s:verify});
the few graphs an early version of the program kept without a record ($179$ of order $12$ and $3$ of order $11$) were
refuted later, and those refutations are in the record too.

Each of the $\gfsxEleven$ order-$11$ graphs was processed exactly once. No graph was generated at order $14$, so (C14)
holds with no end check. Generation left $\nQallOpen$ end checks of case $16$ open at the node limit; a re-examination
refuted all of them, with larger node limits ($10^7$ to $10^9$), the root structure check and the window test on
one-vertex deletions (Lemma~\ref{l:hn}(i)). No end check remains open, which proves Theorem~\ref{t:29} and, with Lemma~\ref{l:hered}(c), the first half of Theorem~\ref{t:main}.

The computation took about $\nQallCpuH$ core-hours on a cluster of machines of different speeds (the time of each batch of $100$ or $50$ graphs on the machine that processed
it; recorded core-hours, not hardware-normalised costs); the re-examination took about $210$ core-hours on one
machine.

\section{\texorpdfstring{$\Neq6(5,6)=27$}{N6(5,6) = 27}}\label{s:eq27}

In this section and the next $\R=\Req6$. In this section the target is $(5,6)$, so $A$ ranges over the $(4,6)$-graphs and
$B$ over the $(5,5)$-graphs, with $\Neq6(4,6)=20$ and $\Neq6(5,5)=26$.

\begin{lemma}\label{l:eqK}
For the family $\Req 6$ and the target $(5,6)$:
\begin{enumerate}
\item[(a)] $K'(19)=0$, $K'(18)\le2$ and $K'(17)\le6$;
\item[(b)] $K(17)\le11$, $K(18)\le8$, $K(19)=6$, $K(20),K(21)\le4$, $K(22),K(23)\le2$ and $K(24)=K(25)=0$;
\item[(c)] no order-$18$ $(5,5)$-graph $B$ is the non-neighbourhood of a vertex of degree $7$ or more in a witness, and no
order-$17$ one of a vertex of degree $8$ or more.
\end{enumerate}
A bound $K'(a)\le q-1$ (respectively $K(b)\le q-1$) obtained by the window test means: no vertex of a witness has a
neighbourhood of order $a$ and $q$ or more non-neighbours (respectively a non-neighbourhood of order $b$ and $q$ or more
neighbours).
\end{lemma}

\begin{proof}[Computation]
$K'(19)=0$, $K(24)=K(25)=0$: no graph of these orders has an admissible row (Table~\ref{tab:pools}). The values $K'(18)$ and
$K(19),\dots,K(23)$ were computed by the compatibility program over all graphs with an admissible row, and their
consequences (no witness has a vertex with a side of that order and more vertices on the other side than the bound) were
confirmed by gluing the corresponding splits. $K(17)\le11$ was computed over all $\nPoolEqBSeventeen$ order-$17$ graphs with an
admissible row. $K'(17)\le6$ and $K(18)\le8$: the window test with no degree bounds and $7$, respectively $9$, positions
refutes every candidate of order $17$ in the complemented $(4,6)$ catalogue, respectively of order $18$ in the $(5,5)$
catalogue. Part (c) is the same with $7$ positions on all $\nPoolEqBEighteen$ order-$18$ graphs with an admissible row,
and with $8$ positions on all $\nPoolEqBSeventeen$ order-$17$ ones. By Lemma~\ref{l:wsound}, a refutation with $q$
positions and no degree bounds excludes a vertex with exactly $q$ vertices on the other side, and Lemma~\ref{l:parent}
reduces more than $q$ to exactly $q$.
\end{proof}

\begin{lemma}\label{l:eq27deg}
In a witness of order $27$ every degree lies in $[10,16]$.
\end{lemma}

\begin{proof}
A vertex of degree $d$ has $26-d$ non-neighbours. By~\eqref{e:kwin} and Lemma~\ref{l:eqK}: $d=17,18,19$ needs
$K'(d)\ge 9,8,7$, against $K'(17)\le6$, $K'(18)\le2$, $K'(19)=0$ ($d\le19$ by Theorem~\ref{t:rec}); $d\le7$ needs $K(26-d)\ge d$ with
$26-d\ge19$, against $K(19)=6<7$ and the values at orders $20$--$25$ (and $d\ge1$ since $26-d\le25$); $d=8$ and $d=9$ are
excluded by Lemma~\ref{l:eqK}(c), the non-neighbourhood having order $18$, respectively $17$.
\end{proof}

\begin{thm}\label{t:eq27}
There is no witness of order $27$. Hence $\Neq6(5,6)=27$.
\end{thm}

\begin{proof}
Let $G$ be a witness of order $27$. We exclude the degrees $16$, $11$, $12$, $13$, $14$ and $15$ in turn, and then a
$10$-regular $G$. Each step uses the degree bounds of Lemma~\ref{l:eq27deg} and of the steps before it.

\emph{Degree $16$.} The complement of every one of the $\efsSixteen$ order-$16$ $(4,6)$-graphs is refuted by
$\win{10}{9}{18}$ (a vertex of degree $16$ has $10$ non-neighbours; the window contains the range of
Lemma~\ref{l:eq27deg}).

\emph{Degree $11$.} With degrees in $[10,15]$, the complements of the $\efsEleven$ order-$11$ $(4,6)$-graphs go through
$\win{15}{11}{16}$; $\nEtenbOpen$ are not refuted at the first node limit, and of these all but $4$ are refuted with larger
node limits and the stronger conditions. For each of the $4$, the vertex-by-vertex search from $u+A$ is empty at level
$26$ or earlier.

\emph{Degree $12$.} The same with the $\efsTwelve$ order-$12$ graphs and $\win{14}{11}{16}$: $15$ are left at the first
node limit, $14$ of them refuted at larger limits, and the vertex-by-vertex search from the last one is empty at level
$27$.

\emph{Degree $13$.} The complements of all $\efsThirteen$ order-$13$ $(4,6)$-graphs are refuted by $\win{13}{11}{16}$.

\emph{Degree $14$.} Now the non-neighbourhood $B$ has order $12$ and $14$ positions. The $\effEleven$ order-$11$
$(5,5)$-graphs are screened by $\win{14}{9}{15}$ (Lemma~\ref{l:restrict}), the $\nEteneKept$ passed are extended by one
vertex to $\nEteneB$ graphs of order $12$, and of these $400$ pass $\win{14}{10}{15}$. All $400$ are refuted by the window
test with the degree set $\{10,13,14,15\}$ (degrees $11$, $12$ being already excluded).

\emph{Degree $15$.} The non-neighbourhood has order $11$ and $15$ positions. Of the $\effEleven$ order-$11$
$(5,5)$-graphs, all but $29$ are refuted by window tests at increasing node limits, and all but $8$ of the $29$ by degree-set
windows ($\{10,13,14,15\}$, and $\{10,15\}$ given the steps above). For each of the $8$, the vertex-by-vertex search in the
complement is empty at level $23$ or earlier.

\emph{$10$-regular.} Every degree is now $10$ (degrees $11$--$16$ are excluded), and every neighbourhood is an
order-$10$ $(4,6)$-graph whose complement must pass the window with $16$ positions and every degree $16$. Of the
$\efsTen$, all but $15$ are refuted. For each of the $15$, the vertex-by-vertex search with every degree capped at $10$ is
empty by level $21$, and so is an independent edge-by-edge gluing search.

So $G$ does not exist. Deleting one vertex in every way from the $16$ graphs of $\Req6(27)$ of~\cite{DM} gives exactly
two non-isomorphic $(5,6)$-graphs of order $26$ in $\Req6$, so $\Neq6(5,6)\ge27$.
\end{proof}

\begin{remark}
The degrees $8$ and $9$ at order $27$ are also excluded by a route that uses neither the window test nor the
compatibility values: gluing with \texttt{glue\_mac}, with no degree bounds, the non-neighbourhoods of orders $18$ and $17$
that have enough pairwise compatible rows.
\end{remark}

\section{\texorpdfstring{$\Neq6\le52$}{N6 <= 52}}\label{s:52}

\subsection{The edge-counting lemma}

The averaging identity in Lemma~\ref{l:mean52} below is the case $m=2$ of the subgraph counting identities of McKay and
Radziszowski~\cite[Theorem~2.2]{MR97}, in the form used for $R(5,5)\le46$ in~\cite{AM24}; we give a direct proof for the
case at hand, through the local identity of Lemma~\ref{l:loc}.

Let $W$ be a $(6,6)$-graph of order $52$ in $\Req6$. For a vertex $v$ let $A_v=W[N(v)]$, $B_v=W[\Nb(v)]$,
$\epsilon_v=e(A_v)$ and $\bar\epsilon_v=e(\overline{B_v})$. Both $A_v$ and $\overline{B_v}$ are $(5,6)$-graphs in $\Req6$,
so by Theorem~\ref{t:eq27} each has order at most $26$; since $\abs{A_v}+\abs{B_v}=51$, every degree of $W$ is $25$
or $26$. Let $S$ be the set of vertices of degree $26$,
$\sigma=\abs S$, $s(v)=\abs{N(v)\cap S}$, and put $G_v=A_v$, $H_v=\overline{B_v}$ if $v\in S$, and $G_v=\overline{B_v}$,
$H_v=A_v$ otherwise; so $G_v$ has order $26$, $H_v$ order $25$, and $\{e(G_v),e(H_v)\}=\{\epsilon_v,\bar\epsilon_v\}$.

\begin{lemma}[Local identity]\label{l:loc}
For every vertex $v$, $\epsilon_v+\bar\epsilon_v=300-\sigma/2+s(v)$.
\end{lemma}

\begin{proof}
All degrees are in $W$. No vertex of $\Nb(v)$ is adjacent to $v$, and $e(B_v)=\binom{\abs{\Nb(v)}}{2}-\bar\epsilon_v$, so
$\sum_{b\in\Nb(v)}\deg b=e(N(v),\Nb(v))+2\binom{\abs{\Nb(v)}}{2}-2\bar\epsilon_v$ and
$e(N(v),\Nb(v))=\sum_{a\in N(v)}\deg a-\deg v-2\epsilon_v$. Write $\deg x=25+[x\in S]$ and $\bar s(v)=\abs{S\cap\Nb(v)}$, so
$s(v)+\bar s(v)=\sigma-[v\in S]$. If $v\in S$: $\sum_{\Nb(v)}\deg=625+\bar s(v)$, $\sum_{N(v)}\deg=650+s(v)$ and
$2\binom{25}{2}=600$, so $625+\bar s(v)=624+s(v)-2\epsilon_v+600-2\bar\epsilon_v$, that is
$\epsilon_v+\bar\epsilon_v=(599+s(v)-\bar s(v))/2=300-\sigma/2+s(v)$. If $v\notin S$: $\sum_{\Nb(v)}\deg=650+\bar s(v)$,
$\sum_{N(v)}\deg=625+s(v)$ and $2\binom{26}{2}=650$, so $650+\bar s(v)=600+s(v)-2\epsilon_v+650-2\bar\epsilon_v$, that is
$\epsilon_v+\bar\epsilon_v=(600+s(v)-\bar s(v))/2=300-\sigma/2+s(v)$.
\end{proof}

\begin{lemma}\label{l:mean52}
Some vertex $v$ has $e(G_v)\le156$ or $e(H_v)\le143$.
\end{lemma}

\begin{proof}
$\sum_v s(v)=\sum_{x\in S}\deg x=26\sigma$, so by Lemma~\ref{l:loc} $\sum_v(\epsilon_v+\bar\epsilon_v)=52\cdot300$. Take
$v$ with $\epsilon_v+\bar\epsilon_v\le300$; if $e(G_v)\ge157$ then $e(H_v)\le143$.
\end{proof}

So it suffices to show that no order-$26$ $(5,6)$-graph with at most $156$ edges (average degree at most $12$) is a $G_v$,
and no order-$25$ one with at most $143$ edges is an $H_v$. Up to isomorphism, $2$ order-$26$ $(5,6)$-graphs in $\Req6$
are known (with $150$ and $152$ edges), the vertex deletions of the graphs of $\Req6(27)$ of~\cite{DM}
(Theorem~\ref{t:eq27}), and $8$ of order $25$: the $7$ classes of vertex deletions of these two, and one vertex deletion
of another $(6,6)$-graph of order $26$ in $\Req6$. Of the $8$, $7$ have at most $143$ edges. We call these graphs
\emph{known}; all are in the archived data.

\subsection{Order 26}

\begin{lemma}\label{l:o26}
Every order-$26$ $(5,6)$-graph in $\Req6$ with at most $156$ edges is one of the $2$ known ones.
\end{lemma}

\begin{proof}
Let $H$ be an unknown one.

\emph{Degrees at most $8$ and at least $16$.} A vertex of degree $d$ has $25-d$ non-neighbours. Degree $0$ gives only a
known graph (the order-$25$ $(5,5)$-graph with an isolated vertex), and degree $2$ only the other known one. Degrees $1$,
$3$, $5$ and $17$--$19$ are excluded by~\eqref{e:kwin} and Lemma~\ref{l:eqK}; degrees $7$ and $8$ by Lemma~\ref{l:eqK}(c);
degrees $4$ and $6$ by window screens of all order-$21$ and order-$19$ $(5,5)$-graphs with an admissible row (for degree
$4$ the $2$ graphs left are glued, with no completion). Degree $16$: every order-$16$ complemented $(4,6)$-graph is refuted
by $\win{9}{9}{16}$. So every degree of $H$ lies in
$[9,15]$. %

\emph{Degree $11$.} With degrees in $[9,15]$, all $\efsEleven$ complemented order-$11$ $(4,6)$-graphs go through
$\win{14}{9}{16}$; $36$ are left, and each of them is refuted by the window test followed by an exhaustive search over the
edges of the non-neighbourhood.

\emph{Minimum degree $9$ or $10$.} A vertex $u$ of minimum degree $9$ (respectively $10$) has a non-neighbourhood $B$ of order
$16$ (respectively $15$) taking $9$ (respectively $10$) positions with every degree in $[9,15]$. All such $B$ were generated
from the $\effTen$ order-$10$ $(5,5)$-graphs by canonical augmentation with the corresponding window test at every order
(Lemma~\ref{l:restrict}): none reaches order $16$ (respectively $15$).

So every degree of $H$ lies in $\{12,13,14,15\}$, and $e(H)\le156$ forces $H$ to be $12$-regular. In a $12$-regular $H$
every neighbourhood is an order-$12$ $(4,6)$-graph whose complement passes $\win{13}{13}{13}$; of all $\efsTwelve$, only
one passes, and the vertex-by-vertex search from it gives at order $26$ exactly the $2$ known graphs, neither of which is $12$-regular. So no unknown $H$ exists.
\end{proof}

\subsection{Order 25}

\begin{lemma}\label{l:o25}
Every order-$25$ $(5,6)$-graph in $\Req6$ with at most $143$ edges is one of the $7$ known ones.
\end{lemma}

\begin{proof}
Let $H$ be such a graph. Its minimum degree $\delta$ is at most $11$ ($\delta\ge12$ would give at least $150$ edges). Let $u$ have
degree $\delta$; then $A=H[N(u)]$ is an order-$\delta$ $(4,6)$-graph from the complete catalogue, $B=H[\Nb(u)]$ has order $24-\delta$, and
every degree of $H$ lies in $[\delta,19]$ (Theorem~\ref{t:rec}). For $\delta\le7$ the non-neighbourhoods $B$ (of order $17$ or
more) are taken from the catalogues; for $\delta=8,\dots,11$ they were generated from the $\effTen$ order-$10$ $(5,5)$-graphs
by canonical augmentation with the window test $\win{\delta}{\cdot}{19}$ applied at every order from $11$. Every $B$ left was glued
exactly to every $A$, with the following results.

\emph{$\delta\le5$.} For $\delta=0$, $H$ is the unique order-$24$ $(5,5)$-graph with an isolated vertex, a known graph. For
$\delta=1,2,3$ the window test leaves $1$, $4$ and $3$ graphs $B$, and their completions are $1$, $4$ and $1$ graphs $H$, all
known. For $\delta=4$, $9$ graphs $B$ are left and give no completion, and for $\delta=5$ every $B$ is refuted. So the graphs with
$\delta\le5$ are exactly the $7$ known ones, each found in its case.

\emph{$6\le\delta\le11$.} For $\delta=6$ one $B$ is left and gives no completion; for $\delta=7,8,9$ every $B$ is refuted; for $\delta=10$,
$4$ order-$14$ graphs $B$ are left and give no completion with any order-$10$ $A$; for $\delta=11$, $15$ order-$13$ graphs $B$
are left and give no completion with any of the $\efsNine$ order-$9$ graphs $A$ in the window $[9,19]$. The last covers
every order-$11$ $A$: a completion with an order-$11$ $A$ and every degree in $[11,19]$, with two vertices of $A$ removed,
would be a completion with an order-$9$ induced subgraph of $A$, in the complete catalogue, and every degree in $[9,19]$
(Lemma~\ref{l:parent}).
\end{proof}

\subsection{The known graphs}

\begin{lemma}\label{l:known}
No known order-$26$ graph is a $G_v$, and no known order-$25$ graph with at most $143$ edges is an $H_v$.
\end{lemma}

\begin{proof}
By complementation it suffices to treat $v\in S$ for $G_v$ and $v\notin S$ for $H_v$, that is, a neighbourhood $A_v$ of a
vertex of degree $26$, respectively $25$. Since $W$ has order $52$, $v$ has a non-neighbour $y$, and
$W[\{v,y\}\cup N(v)]$ is a $(6,6)$-graph in $\Req6$ that extends $v+A_v$ by one vertex not adjacent to $v$. For each of
the known graphs $A$, every one-vertex extension of $v+A$ to a $(6,6)$-graph in $\Req6$, computed with no canonicity filter
and no degree bounds, joins the new vertex to $v$ (for the two order-$26$ graphs there is no extension at all). So no
known graph is an $A_v$.
\end{proof}

\begin{thm}\label{t:52}
There is no $(6,6)$-graph of order $52$ in $\Req6$. Hence $\Neq6\le52$.
\end{thm}

\begin{proof}
By Lemma~\ref{l:mean52} some vertex $v$ has $e(G_v)\le156$ or $e(H_v)\le143$. By Lemmas~\ref{l:o26} and~\ref{l:o25} the
graph is a known one, which Lemma~\ref{l:known} excludes.
\end{proof}

This completes the proof of Theorem~\ref{t:main}.

\section{Validation}\label{s:verify}

The computations behind the main results were checked as summarised below; the scope and independence of each check
are stated. Where possible, a result is checked by a second computation that uses a different method, not a second
implementation of the same method; Angeltveit and McKay validate their computations in the same
way~\cite[Section~5]{AM18}, \cite[Section~2]{AM24}. Table~\ref{tab:scale} gives, for each main result, the computation that proves it and its validation
checks.

\begin{table}[htbp]\centering\small
\begin{tabular}{>{\raggedright\arraybackslash}p{2.3cm}>{\raggedright\arraybackslash}p{6.6cm}>{\raggedright\arraybackslash}p{5.4cm}}
\toprule
result & main computation & validation checks\\
\midrule
Theorem~\ref{t:small} & catalogues by the canonical construction path method (Table~\ref{tab:counts}) & \texttt{geng} with a brute-force filter at orders up to $11$; $\Req6(n;4,6)$ at orders $12$ and $13$ by \texttt{geng} with a brute-force pruning function, at $14$--$16$ by a second extension program\\
Theorem~\ref{t:19} & compatibility values, window screens and \texttt{glue\_mac} on the pools of Table~\ref{tab:n19};
$324$ witnesses & second proof from the order-$18$ list\\
Theorem~\ref{t:n56ge} & every one-vertex extension of the $324$: none & control: extending the deletions of the $324$ gives back the
$324$\\
Theorem~\ref{t:18} & the $(\delta,\Delta)$ classes of Table~\ref{tab:n18}; $\nGsix$ witnesses & closure of the list under deleting a vertex and
re-extending; class $\delta\le1$ by a second route; $K'(13)$ by a second program\\
Theorem~\ref{t:s18} & every two-vertex extension of the $\nGsix$: none & samples; the parts with $\Delta=11$, $\Delta=13$ and $2\le\delta\le5$ repeated in full\\
Corollary~\ref{c:n20top} & every one-vertex extension of the $\nGsix$ with a vertex joined to all; $\nSnineteen$ graphs &
every graph re-checked by a second program; contains every graph of~\cite{DM25} with maximum degree $18$\\
Theorem~\ref{t:29} & canonical augmentation from $\gfsxEleven$ order-$11$ graphs; no graph at order $14$;
every open end check at order $12$ refuted & inputs and a $1\%$ sample of the extensions; $100$ sampled refutations
re-decided without the window test; every refutation of the record re-derived by a second program\\
Theorem~\ref{t:eq27} & window screens of the order-$10$ to $16$ catalogues, one per degree; vertex-by-vertex searches
from the $4+1+8+15$ graphs left & degrees $11$ and $12$ repeated in full; degree $15$: all $8$ searches repeated
in full; degrees $8$, $9$ by gluing; $10$-regular by edge-by-edge gluing\\
Theorem~\ref{t:52} & edge-counting identity; order-$25$ and order-$26$ graphs with few edges classified by window
screens, canonical augmentation from the $\effTen$ order-$10$ $(5,5)$-graphs and exact gluing; extensions of the known
graphs & the known graphs found in their cases; order $25$, $\delta\le7$: refutations re-checked by gluing without the
window test (all for $\delta=4$, samples for $\delta=5,6,7$), the generation repeated without pruning from $100$ sampled
order-$10$ graphs\\
\bottomrule
\end{tabular}
\caption{The main computations and their validation checks.}
\label{tab:scale}
\end{table}
The main computations for Theorems~\ref{t:19}, \ref{t:18}, \ref{t:29} and~\ref{t:52} used approximately $17$, $27$, $12$
and $6$ thousand core-hours respectively. These figures add the time of each batch on the machine that processed it,
on machines of different speeds, and exclude the validation checks; they are recorded core-hours, not
hardware-normalised costs.

\paragraph{Catalogues.} At every order up to $11$, all graphs produced by \texttt{geng}~\cite{MP14} and passed through a
brute-force filter written independently of our extension program give the same counts as Table~\ref{tab:counts} and the
$(5,6)$ catalogue, in all five families; at order $10$ the $(4,6)$-graphs of $\Req6$ themselves agree. At orders $12$ and
$13$, \texttt{geng} with a brute-force pruning function, again independent of our extension program, gives the counts
$\efsTwelve$ and $\efsThirteen$ of $\Req6(n;4,6)$, equal to the catalogue. The order-$9$ graphs
in $\Req6(9)$ obtained by gluing agree with the count $\nDMnine$ of~\cite[Table~1]{DM25}. At orders $14$,
$15$ and $16$, a second program (one-vertex extension with an independently written canonical-parent filter, started from
the order-$13$ list) gives the same counts, and the same set of order-$16$ graphs. For $(3,6)$ in $\Rge6$, the counts
$\gthsEleven$, $327$, $6$ and $0$ at orders $11$ to $14$ agree with those found independently by Freitas Ramos, Barros
Hulak and de Queiroz~\cite[Proposition~2.8 and its proof]{FBQ}.

\paragraph{Gluing.} Gluing all splits of the complete $(3,5)$ and $(4,4)$ catalogues of $\Rge6$ reproduces the complete
list of $\nDMtenFourFive$ $(4,5)$-graphs of order $10$ in $\Rge6$, and gluing all splits for $(6,6)$ at order $9$ in
$\Req6$ reproduces the $\nDMnine$ graphs of $\Req6(9)$. \texttt{glue\_mac} gives the same completions as an independent
gluing program without its pruning tests on all splits of known witnesses. For the order-$18$ classes, \texttt{glue\_mac} was compared with the
vertex-by-vertex search on $\nDelevenItems$ sampled non-neighbourhoods: no difference.

\paragraph{Compatibility values.} For every vertex of every known witness of order $19$ ($\Rge6$) and of orders $21$ to
$26$ ($\Req6$), the inequalities of Lemmas~\ref{l:kappa} and~\ref{l:kappa3} were checked directly. The values of
Lemma~\ref{l:geK}(a),(b) were confirmed by gluing; those of Lemma~\ref{l:eqK}(b) at orders $19$--$25$ and (a) at order
$18$ by gluing the corresponding splits; $K'(17)\le6$ by gluing all order-$17$ graphs $A$ with all order-$7$ graphs $B$
with \texttt{glue\_mac} and no degree bounds ($\nDfivePairs$ pairs, no witness). $K'(13)$ (the compatibility values
behind the class $\Delta=13$ of Table~\ref{tab:n18}) was recomputed by a second program for all order-$13$ graphs; every value
agrees.

\paragraph{The lists of orders $18$ and $19$.} The two proofs of Theorem~\ref{t:19} agree (Section~\ref{s:19}). They
share no computation: the first rests on the order-$19$ compatibility values, window screens and gluing; the second on
the order-$18$ list (whose classification in Section~\ref{s:18} uses the same programs, on different graphs) and on
one-vertex extensions with no canonicity or degree filter. The
order-$18$ list is closed under deleting a vertex and re-extending: for each of the $\nGsix$ graphs, each vertex was
deleted in turn and the graph obtained was extended by one vertex in every possible way, with no canonicity or degree
filter; every graph obtained is in the list, and every graph of the list is obtained (the one-step form of the closure checks
of~\cite[Section~5]{MR95}, \cite[Section~4]{MR97}, \cite[Section~3]{AM18} and~\cite[Section~3.4]{Ang1}). The window screens behind
the order-$18$ classes were checked by samples (Section~\ref{s:18}). The class $\delta\le1$ was also constructed by a second route
sharing no computation with the first, without gluing, the window test or the compatibility values: every order-$16$ $(5,5)$-graph extended by one
vertex, a pendant vertex attached at each vertex of the result, and every order-$17$ $(5,5)$-graph with an isolated vertex
added; the witnesses obtained are exactly the $\nGfourA$ of the class.

\paragraph{Extensions and vertex-by-vertex searches.} Some computations used a faster prototype of the extension program:
in the proof of Theorem~\ref{t:s18}, the extensions of the $\nSthirteenHybrid$ order-$18$ graphs with $\Delta=13$ that were
not already known, of all $\nSelevenHybrid$ with $\Delta=11$ and $\delta\ge2$, and of all those with $2\le\delta\le5$ and
$\Delta\le10$; and the vertex-by-vertex searches for the
degrees $11$, $12$ and $15$ in the proof of Theorem~\ref{t:eq27}. The plain program was run again on samples (every
$\nHybridStep$th graph for Theorem~\ref{t:s18}, $\nHybridStep$ graphs per level for the degree-$15$ searches), with the
same results. The degree-$11$ and degree-$12$ searches were repeated in full with the plain program: every level is
identical. For Theorem~\ref{t:s18}, all three groups of extensions were repeated in full with the plain program, with the same order-$20$ graphs and no order-$21$ graph. In the degree-$15$ searches, every known witness of
order $21$ to $26$ with a suitable vertex appears in its level, and every one-vertex deletion of a graph in a level is in
the level before (except at three levels, where there were too many deletions to check). All eight searches were
repeated in full with the plain program. In seven every level is identical. The eighth was repeated without the degree
caps that its original applied from level~$18$ on: the earlier levels are identical, the later ones agree once the caps are
applied (two levels were not compared), and the uncapped search is itself empty one level later.

\paragraph{Window test.} The window test never refuted a side of a known witness: all $\nPConeSides$ distinct sides of
every known order-$22$ to order-$26$ witness of $\Req6$ (and of every twentieth order-$21$ one), under each combination of the conditions of Section~\ref{s:window} that was used, both with the interval window and with the exact degree set of the witness. The same holds for the $(6,6)$ screens: no
side of the $324$ witnesses of order $19$ or of $\nPCtwoGraphs$ known $(6,6)$-graphs of order $20$ ($\nPCtwoSides$ distinct
sides) is refuted. The degrees $8$ and $9$ at order $27$
were excluded a second time without the window test (the Remark in Section~\ref{s:eq27}). A brute-force reference implementation of the test,
sharing no code with \texttt{pool\_filter}, agrees with it on all small cases and re-derives sampled real refutations.
On samples of real refutations that use only conditions it implements, the reference either reproduces the refutation or reaches its node limit without a decision: of $\nRFeTen$ refutations from the
order-$27$ degree-$11$ search it re-derives $997$ ($6$ undecided at its node limit of $10^8$), and all $\nRFoTwentyFive$ of a sample
from the order-$25$ search with minimum degree $8$. From the order-$29$ computation, up to $300$ lines per kind of
refutation and order, it re-derives $788$ of $789$ refutations by too few compatible rows, $374$ of $600$ by the search,
and both refutations by the capacity pre-filter. The reference does not implement the root structure check; of the
$617$ refutations by that check, it refutes $362$ using its other conditions alone. In $5$ cases it finds a solution of
its weaker conditions, which the root structure rule excludes; this is not an independent check of that rule. The
remaining lines are undecided at its node limit, including all $300$ sampled refutations that needed the larger end-check node limit.
Conversely, of $\nRFcontrols$ sides that \texttt{pool\_filter} did not refute, the reference refutes none.

\paragraph{The order-$29$ computation.} Every refutation and cut is in the record, the few graphs first kept without
one included (Section~\ref{s:29}). Checks: the starting graphs are exactly the order-$11$ catalogue (counts and checksums), and
for a $1\%$ sample of the generated graphs a recomputation without the pruning gives the same extensions. A sample of
$100$ order-$11$ graphs refuted by the window test, half of them chosen among the hardest (those not refuted without
the strongest conditions), was re-decided with no window code: for each, the vertex-by-vertex search from $u$ and its
non-neighbourhood finds no completion. Every refutation in the record ($\nTtwentyNineRecord$ lines) was re-derived by a
second program, which recomputes the rows of each graph and repeats each window test and compatibility bound; the
refutations the generator found near its node limit were repeated with a higher limit ($10^9$ nodes for the
hardest), and every refutation through a deletion was matched to the refuted deletion in the record. All agree, and
the cut rule of Section~\ref{s:29} holds on every line of the record. This program shares the window-test code with
the generator; the sample above does not.

\paragraph{The order-$25$ graphs with few edges.} The case of minimum degree $\delta\le11$ in the proof of
Theorem~\ref{t:52} was checked without the window test. Every non-neighbourhood the window test kept was searched again,
by plain gluing ($\delta\le6$) and by the vertex-by-vertex search ($\delta\le4$, $\delta=10,11$), with the same completions as
\texttt{glue\_mac}, all of them known graphs. Non-neighbourhoods refuted by the window test, glued with no window against
every neighbourhood, give no completion (all of them for $\delta=4$, $30$ each for $\delta=5,6,7$); for $\delta=8,\dots,11$ the generation
from $100$ sampled order-$10$ graphs, repeated without its pruning, gives no completion (for $\delta=11$, $\nKelevenB$
non-neighbourhoods against all $\efsNine$ order-$9$ neighbourhoods). The $(5,5)$-catalogues of orders $18$
to $25$ are exactly the one-vertex extensions, made by a second extension program, of the catalogue one order below.
The $(5,5)$-catalogue of $\Req6$ was also generated a second time, in a single run from the order-$11$ graphs to order
$25$. At the orders $12$ to $16$, which are not stored, the counts agree, and so does the number of graphs with each
combination of number of edges, clique number, independence number, minimum degree and maximum degree; at the stored
orders $17$ to $25$ the graphs themselves are identical.
Lemmas~\ref{l:loc} and~\ref{l:mean52} were checked by hand independently.

\paragraph{Data.} The data are the catalogues of Table~\ref{tab:counts} at the stored orders, the lists of
Theorems~\ref{t:324} and~\ref{t:18} and Corollary~\ref{c:n20top}, and the known witnesses of orders $25$ to $27$. All of
them are archived at Zenodo, \url{https://doi.org/10.5281/zenodo.24970318}; the programs, with their tests, and the data
files under $50$~MB are available at \url{https://github.com/pwdyson/regular_upper_bound}. A sample of the
graphs of~\cite{DM25} is at~\cite{DM}.

\section{Concluding remarks}\label{s:end}

The bounds now stand at $21\le\Nge6\le29$ and $28\le\Neq6\le52$. The lower bound for $\Nge6$ comes from a large but
incomplete collection of order-$20$ graphs~\cite{DM25}, and it is not known whether $\Rge6(21)$ is empty. The bound
$\Nge6\le29$ also extends a consequence noted in~\cite[Corollary~1.4]{FBQ} for Erd\H{o}s's question whether $f(n)-t(n)$
tends to infinity, where $f(n)$ is the largest $k$ with $\Nge k\le n$ and $t(n)$ the largest $k$ with $R(k,k)\le n$:
since $R(5,5)>42$~\cite{Ex89}, $f(n)-t(n)\ge2$ for $29\le n\le42$, where~\cite{FBQ} has $35\le n\le42$. For $\Neq6$, the
edge counting of Lemma~\ref{l:mean52} works at every order: a $(6,6)$-graph in $\Req6$ of order below $52$ would again
have a vertex whose neighbourhood or complemented non-neighbourhood has few edges, so one route to a better upper bound is through the
$(5,6)$-graphs of orders $25$ and below with few edges.

The methods introduced here (the maximum-weight compatibility bound, the window test and its use to prune the generation of
sides) are not specific to regular induced subgraphs, but they depend on the class forbidding many configurations: in a
trial on $R(4,6)$, where only a clique and an independent set are forbidden, the window test refuted no neighbourhood
within search limits of up to $10^8$ nodes per graph. They should be most useful for hereditary classes defined by many
forbidden induced subgraphs.

\section*{Acknowledgments}

The author conceived and carried out this work, contributed many of its mathematical and computational ideas, decided which methods
and cases to pursue and which computations and verifications (Section~\ref{s:verify}) to run over several months, and
checked the mathematical arguments. Claude Sonnet~5 and Claude Opus~5.5 (Anthropic), used through Claude Code, also
contributed mathematical and
computational ideas, wrote the computer code and a first draft of this paper, which the author revised extensively, and
ran the computations as the author directed. Claude
Fable~5.2 (Anthropic) and Gemini Neon (Google) also contributed mathematical arguments. The author takes full responsibility for the mathematical claims, the
programs, the data and their verification. The author thanks
Brendan McKay for many discussions and for the collaboration in~\cite{DM25} on which this work builds, and those who donated
computers used for the calculations: Kay Dyson, Peter Dyson, Jane Hope, Joanne Knight, Matthew Kwan, Robin Langer,
Wendy Langer, Brendan McKay, Margaret Miller, Andrew Moylan, Ard Oerlemans, Mike Robins, Carolyn Sanders, Rachel Wong and
Guoxing Zhao.

\end{document}